\documentclass[11pt,reqno]{amsart}
\usepackage{amssymb,xfrac}
\usepackage{amsmath}
\usepackage{color}
\usepackage{graphics, cite, bookmark}
\usepackage{epsfig}
\usepackage{hyperref}
\usepackage{epstopdf}
\usepackage{ esint }
\usepackage{amsthm}
\usepackage{lmodern}
\usepackage{bm}
\newtheorem{theorem}{Theorem}[section]
\newtheorem*{theorem*}{Theorem}
\newtheorem{lemma}[theorem]{Lemma}

\newtheorem{proposition}[theorem]{Proposition}

\theoremstyle{definition}

\theoremstyle{remark}
\newtheorem{remark}{Remark}[section]

\numberwithin{equation}{section}

\allowdisplaybreaks[4]  % 1-4，数值越大越允许换行
\def\be{\begin{equation}}
	\def\ee{\end{equation}}

\def\beal{\begin{equation}\begin{aligned}}
		\def\enal{\end{aligned}\end{equation}}

\def\bma#1\ema{{\allowdisplaybreaks\begin{aligned}#1\end{aligned}}}

\def\R{\mathbb{R}}
\title[Vlasov-Poisson type equations]{Global classical solutions to the Vlasov-Poisson type equations with infinite kinetic energy }
\author[W. Cao]{Wentao Cao}
\address{Academy for Multidisciplinary Studies, Capital Normal University, West 3rd Ring North Road 105, Beijing, 100048, P.R. China.}
\email{cwtmath@cnu.edu.cn}

\author[L. Wang]{Lu Wang}
\address{School of Mathematical Sciences, Capital Normal University, Beijing 100048, P.R. China}
\email{15049238798@163.com}

\date{\today}


\begin{document}
	\maketitle
	\begin{abstract}
		We investigate the Cauchy problem for a class of three-dimensional Vlasov-Poisson-type equations with initial data that may have infinite kinetic energy. This class includes the standard, screened, and ionic Vlasov-Poisson equations as special cases. Under the finite-mass condition and suitable decay conditions in a velocity-shifted coordinate, we establish the global existence and uniqueness of a classical solution.
	\end{abstract}

	\section{Introduction}
	
	In this paper, we consider the following Cauchy problem for the Vlasov-Poisson-type equations:
	\begin{equation}\label{1.5}
		\begin{cases}
			\partial_t f+\bm{v}\cdot\nabla_{\bm x} f+\bm{E}\cdot\nabla_{\bm v} f=0,
			\\
			\Delta U=F(\bm{x},U)-\rho,\\
			\displaystyle 	\bm{E}(t,\bm{x})=-\nabla_{\bm{x}}U,  \quad \rho(t,\bm{x})=\int_{\R^3}f(t,\bm{x},\bm{v})d\bm{v},
			\\
			\lim\limits_{|\bm{x}|\rightarrow\infty}U(\bm{x})=0,\quad 
			f(0,\bm{x},\bm{v})=f_0(\bm{x},\bm{v})\\
		\end{cases}
	\end{equation}
	Here $f(t, \bm x, \bm v)$ denotes the particle distribution function at time $t$ and position $\bm x$, with velocity $\bm v$, $\bm E(t, \bm x)$ is the electric field and $F(\bm x, U)$ depends on position and the electrostatic potential $U$. These equations include several kinetic models:
	\begin{itemize}
		\item When $F(\bm x, U)\equiv 0,$  \eqref{1.5} reduces to the standard Vlasov--Poisson system. It is a celebrated model for the evolution of a collisionless plasma under a self-consistent electrostatic field.
		\item When $F(\bm x, U)\equiv m^{2}U$ with some constant $m,$ \eqref{1.5} reduces to the screened Vlasov--Poisson system.  It models interparticle interactions through a Yukawa potential, also known as a screened Coulomb potential.
		\item When $F(\bm x, U)\equiv g(\bm x)e^{U}$, \eqref{1.5} is called the ionic Vlasov-Poisson system or the Vlasov-Poisson model for massless electrons.  It arises asymptotically as the electron-to-ion mass ratio tends to zero. Sometimes,  $F=e^U-1$ is also considered.
	\end{itemize}
	
	\subsection{Background}
	The standard Vlasov--Poisson system, a special case of \eqref{1.5}, has a rich mathematical study history. In the two-dimensional case, Ukai and Okabe~\cite{SUkai} established the global existence and uniqueness of classical solutions for initial data with algebraic decay, while Wollman~\cite{SWollman} proved the same conclusion when the initial data is compactly supported in both the spatial and velocity variables.  Global existence of classical solutions in three dimensions was established during the 1970s--1990s. Batt~\cite{JBatt} obtained the existence and uniqueness of classical solutions with spherical symmetric assumption. Bardos and Degond~\cite{CBardos} proved global existence and uniqueness for sufficiently small initial data. Schaeffer~\cite{JSchaeffer} achieved the global existence and uniqueness of classical solutions when the initial data is large but enjoys compact support. 
	Subsequently, Pfaffelmoser~\cite{Pfaffelmoser1992} and Lions and Perthame~\cite{Lions1991-2} developed characteristic estimates and the propagation of higher-order velocity moments, respectively, to establish the global existence and uniqueness of classical solutions for general initial data.
	 For the screened Vlasov-Poisson system, in the relativistic case, Ha and Lee~\cite{Ha2007} established global existence and uniform $L^1$-stability estimates of classical solutions. Using the vector field method,  Duan~\cite{Duan} proved global existence and uniqueness of small solutions in two and three dimensions. He also got optimal decay estimates for higher-order derivatives of solutions. Existence and uniqueness of solutions with infinite mass were also established in~\cite{Chenzili2012,Chenzili2013,CaprinoS2002}, assuming that the initial data decay exponentially in velocity. As for the ionic Vlasov-Poisson equation,  the exponential nonlinearity in the Poisson equation makes the analysis more challenging
	than in the electronic case. Bouchut~\cite{FBouchut} constructed global weak solutions in $\R^3$ for the ionic model under a smallness condition on the electron mass. Han-Kwan and Iacobelli~\cite{DanielHan-Kwan} studied the one-dimensional case, while Griffin-Pickering and Iacobelli~\cite{GriffinPickering,MGriffin-Pickering} proved global well-posedness on the three-dimensional torus and in $\R^3$ for initial data with bounded velocity moments and sufficiently
	fast decay.  Cesbron and Iacobelli~\cite{LudovicCesbron} extended these results
	to bounded convex domains with specular reflection and $F(\bm x, U)=e^U-1$ treating both Dirichlet and Neumann boundary conditions for the potential.

	Many of the above results about \eqref{1.5} consider solutions of finite kinetic energy. However, there is no {\it a priori} physical reason to restrict to finite-energy data. In fact, in many physically relevant situations, such as expanding plasmas or power-law tails, solutions exhibit infinite kinetic energy.  In 1982, Kharchenko~\cite{Kharchenko1982} studied statistical solutions of the Vlasov equation with infinite kinetic energy. Mischler and Perthame~\cite{Mischler1997} subsequently established the existence of renormalized and
	distributional solutions to the Boltzmann equation for initial data with infinite energy. Using the
	conservation of the second modified moment $|\bm{x}-(1+t)\bm{v}|^2f$, they replaced the classical energy assumption
	by the boundedness of the corresponding initial moment $|\bm{x}-\bm{v}|^{2}f_{0}$, which allows initial data with infinite kinetic energy. The physical background for this condition is that particles in the far-field may also have large velocity. This strategy  motivated subsequent works. For the electronic model, Chen and Zhang~\cite{Chenzili2016}  studied the standard Vlasov-Poisson system with infinite kinetic energy and proved the global existence of classical solutions with compact support in a velocity-shifted coordinate $\bm x-\alpha \bm v$ (we call in this way). They~\cite{ZChen} subsequently studied the equations with radiation damping and proved global existence under algebraic decay assumptions on the initial data. Related techniques have also been applied to the Vlasov-Poisson-Fokker-Planck system with velocity diffusion~\cite{JBWei} and point charges~\cite{DHLi}.
	
	\subsection{Main result and strategy}
	
	We study classical solutions to the Cauchy problem for the Vlasov-Poisson equations \eqref{1.5} with initial data that may have infinite kinetic energy. 
%	As in~\cite{Chenzili2016}, we assume the initial modified energy in a velocity-shifted coordinate is finite. 
%	
%	
%	Let  
%	\begin{align}\label{ef0}
%		e(f_{0}):=\frac{1}{2}\int_{\R^3}\int_{\R^3}\left|\bm{v}-\frac{\bm{x}}{\alpha} \right|^{2}f_{0}d\bm{v}d\bm{x}+\int_{\R^3}\int_0^{U_0}\!\!s\partial_sF(\bm{x},s)ds d\bm{x}+\frac{1}{2}\int_{\R^3}|\bm E_{0}|^{2}d\bm{x} 
%	\end{align}
%	for some $\alpha>0$, where $\bm E_0=-\nabla_{\bm x}U_0$ and $U_0$ is the solution to the nonlinear Poisson equation corresponding to $f_0.$ 
	%	We also assume the
	%	pointwise decay condition $f_{0}(\bm{x},\bm{v})\leq \frac{C}{\left(1+\left|\bm{v}-\frac{\bm{x}}{\alpha} \right|  \right)^{\gamma} }$ for some $\gamma>3$. Under these assumptions,
	To establish solvability of the nonlinear Poisson equation, we assume the source term $F(\bm{x},s)\in C^{1}(\R^3\times\R)$ satisfies 
	\begin{align}
		&\partial_{s}F(\bm{x},s)\geq0\label{1.13},\\
		&\left|\bm{x}\cdot\nabla_{\bm{x}}\Psi(\bm{x},s) \right|\leq M\Psi(\bm{x},s)\label{1.16},\\
		&\|F(\bm x, 0)\|_{L^1(\R^3)}+\|\bm{x}F(\bm{x},0)\|_{L^{2}(\R^3)}\leq M\label{1.15} 
	\end{align}
	for some constant $M>0$, where 
	\begin{align*}
		\Psi(\bm{x},s):=\int_{0}^{s}(F(\bm{x},s)-F(\bm{x},0))ds.
	\end{align*}
	Moreover, for any $R>0$, there exists a constant $C_*(R)$ such that
	%	For each $R > 0$, assume that there is a constant $C_{R}$ such that
	\begin{align}
		&\sup_{\bm{x}\in \R^3, |s|\leq R}(|F(\bm x, s)|+|\nabla_{\bm x}F(\bm x, s)|+|\partial_sF(\bm x, s)|)\leq C_*(R). \label{1.10}
	\end{align}
Taking $R=1$ in \eqref{1.10}, with \eqref{1.15}, we have
\begin{align}
F(\bm{x},0) \text{ is bounded in } L^1(\R^3)\cap L^{\infty}(\R^3)\label{1.14}.
\end{align}
Then we can prove the following result on the global existence to \eqref{1.5}.
	%	With this notation, the nonlinear Poisson equation $\Delta U=F(\bm{x},U)-\rho(t,\bm{x})$ becomes $	-\Delta U+\beta(\bm{x},U)=\rho(t,\bm{x})-F(\bm{x},0)$.
	\begin{theorem}[Main theorem]\label{main1.1}
		Let $0\leq f_0(x, v) \in C^{1}({\R^3}\times{\R^3})\cap L^{1}({\R^3}\times{\R^3})$ satisfy
		\begin{align}
			&\int_{\R^3}\int_{\R^3}\left|\bm{v}-\frac{\bm{x}}{\alpha} \right|^{2}f_{0}d\bm{v}d\bm{x}\leq L_0 \label{1.8}, \\
			& f_{0}(\bm{x},\bm{v})+\left| \nabla_{\bm x} f_{0} (\bm{x},\bm{v})\right|+\left| \nabla_{\bm v} f_{0} (\bm{x},\bm{v})\right|\leq \frac{L_0}{\left(1+\left|\bm{v}-\frac{\bm{x}}{\alpha} \right|  \right)^{\gamma} }\label{1.6}
			%	&\left| \nabla f_{0} (\bm{x},\bm{v})\right|\leq \frac{L_0}{\left(1+\left|\bm{v}-\frac{\bm{x}}{\alpha} \right|  \right)^{\gamma} },\quad  \gamma>3\label{1.7},\\			
		\end{align}
		for some constants $\gamma>3,\,\alpha>0,\, L_{0}>1$. 
		Assume that the source term $F(\bm x, s)$ satisfies \eqref{1.13}--\eqref{1.10}.   
		Then, for every $T>0$ the Cauchy problem \eqref{1.5} admits a unique global solution $f(t, \bm{x},\bm{v})\in C^1([0, T]\times\R^3\times\R^3)$. 
		%Uniqueness holds in the class with the finite-time weighted function and derivative bounds and field regularity established below.
	\end{theorem}
	
	\begin{remark}
		We note that the source terms corresponding to the standard Vlasov-Poisson equation $F(\bm x, s)=0,$ the screened Vlasov-Poisson equations  $F(\bm x, s)=m^2U$ and the related ionic Vlasov-Poisson equations $F(\bm x, s)=e^U-1$ satisfy the conditions \eqref{1.13}--\eqref{1.10}. For the standard ionic Vlasov--Poisson system, if the nonnegative function $g(\bm x)$ satisfies 
		\[g(\bm x)\in L^1(\R^3)\cap L^\infty(\R^3), \text{ and } |\bm x||\nabla g(\bm x)|\leq M g(\bm x),\]
		then $F(\bm x, s)=g(\bm x)e^U$ also satisfies the conditions \eqref{1.13}--\eqref{1.10}.  Indeed, \eqref{1.16}, \eqref{1.13} and \eqref{1.10} hold obviously. Noting that
		\[\nabla (\bm x g(\bm x))=g(\bm x)\textrm{Id}+\bm x\otimes\nabla g(\bm x),\]
		by Sobolev embedding we will get that $\bm x g(\bm x)$ is also bounded in $L^2(\R^3).$ With $F(\bm x, 0)=g(\bm x)$ we have that \eqref{1.15} also holds.
		Therefore, we establish global classical existence results for the standard, screened, and ionic Vlasov--Poisson systems to initial data with infinite kinetic energy.
	\end{remark}
	
	The main difficulty is the interaction between the infinite kinetic energy and the nonlinearity of the source term in the Poisson equation. To address this difficulty, we first combine a continuity argument with variational methods to establish solvability and estimates for the nonlinear Poisson equation under the a priori assumption $\left\|\rho \right\|_{L^\frac{5}{3}}<\infty$. Then, motivated by  Chen and Zhang \cite{Chenzili2016},  Han-Kwan and Iacobelli \cite{DanielHan-Kwan} and  Griffin-Pickering--Iacobelli \cite{GriffinPickering}, we introduce the following modified energy in velocity-shifted coordinate
	\begin{align}\label{e-f}
		e(f):=\frac{1}{2}\int_{\R^3}\int_{\R^3}\left|\bm{v}-\frac{\bm{x}}{t+\alpha} \right|^{2}fd\bm{v}d\bm{x}+\int_{\R^3}\int_0^Us\partial_sF(\bm x, s)d\bm{x}+\frac{1}{2}\int_{\R^3}|\bm E|^{2}d\bm{x}. 
	\end{align}
	and decompose $U=\overline{U}+\widehat{U}$, where $\overline{U}$ is a solution to the linear part of the Poisson equation and $\widehat U$ solves the remaining nonlinear part. After deriving the $L^1$ bound of $F(\bm x, U)$ and the modified energy estimates, we can close the {\it a priori } assumption on $\rho$. Finally, we adapt Pfaffelmoser's argument to our setting to control $L^1$ bound of $\bm E$ along the characteristics, which implies the global existence of classical solutions.
	
	\subsection{Organization and notations} The paper is organized as follows. In Section~\ref{s-poisson} we establish the solvability of the nonlinear Poisson equation  and some necessary estimates. 
	Section~\ref{s-local} is devoted to proving the local existence of the Cauchy problem \eqref{1.5} in the setting of Theorem~\ref{main1.1} via Schauder's fixed point theorem. In Section~\ref{s-global}, we first establish the modified energy inequality, which yields bounds for $\rho.$ Then we estimate the $L^1$ norm of $\bm E$ along the characteristics, which then implies the global existence of the solutions. Finally we show the uniqueness of the classical solution and complete the proof of Theorem~\ref{main1.1}.  In our paper, $C$ denotes uniform constant which may vary from line to line and $C(\cdot)$ and $C_*(\cdot)$ denote constants depending also on the emphasized parameter in the bracket.

	\subsection{Acknowledgments and AI disclosure} 
	W. Cao acknowledges the support of National Natural Science Foundation of China (12471224).
	This paper was written by the authors and was not generated by artificial
	intelligence. LLM was used to assist with  the construction of test functions in the proof for Lemma \ref{l1-bound}, English-language editing and checking
	the correctness of the mathematical calculations. The other mathematical ideas, arguments,  proofs, and conclusions are those of the authors, who take full responsibility for the contents of the paper.

	\section{Existence and estimates of nonlinear Poisson equations}\label{s-poisson}

	We consider the following nonlinear Poisson equation satisfied by the total electric potential using variational methods
	\begin{equation}\label{possion}
		-\Delta U=\rho(t,\bm{x})-F(\bm{x},U),\quad \lim_{|x|\to\infty}U=0.
	\end{equation}
	Let
	\begin{align*}
		\dot{W}^{1,2}(\R^3):=\left\lbrace h: \R^3\rightarrow\R: h\in L^{6}(\R^3), \nabla h\in L^{2}(\R^3)\right\rbrace ,
	\end{align*}
	and define the energy functional
	\begin{align*}
		J(h):=\begin{cases}
			\displaystyle\int_{\R^3}\left(\frac{1}{2}|\nabla h(\bm{x})|^{2}d\bm{x}+\Psi(\bm{x},h)-h(\bm{x})(\rho-F(\bm x,0))\right)d\bm{x}, \text{ if }\int_{\R^3}\Psi(\bm{x},h) \,d\bm{x}<\infty\,;\\ \displaystyle
			+\infty,\quad \text{ if } \int_{\R^3}\Psi(\bm{x},h) \,d\bm{x}=\infty\,,
		\end{cases}			
	\end{align*}
	where 
	\[\Psi(\bm x, h)=\int_0^h %\beta(\bm x, s)ds, \text{ and }\beta(\bm x, s)=
	(F(\bm x, s)-F(\bm x, 0))ds.\]
	Obviously,  $J(0)=0$ and then $J(h)$ is not identically infinite.
	\begin{proposition}\label{lemma2.2}
		Let $\rho \in L^1(\R^3)\cap L^{\frac{5}{3}}(\R^3)$ be given and $F(x, s)$ satisfies the conditions \eqref{1.13}--\eqref{1.10}. Then there exists a solution $U(\bm{x}) \in \dot{W}^{1,2}(\R^3)$ to \eqref{possion} satisfying
		\begin{align*}
			\left\|U \right\|_{L^\infty(\R^3)}\leq& C \|\rho-F(\bm{x},0)\|^{\frac{1}{6}}_{L^1(\R^3)}\|\rho-F(\bm{x},0)\|^{\frac{5}{6}}_{L^{\frac{5}{3}}(\R^3)}\,,\\
			\left\|U \right\|_{L^6(\R^3)}+ \left\|\nabla U \right\|_{L^2(\R^3)}\leq & C\|\rho-F(\bm{x},0)\|^{\frac{7}{12}}_{L^1(\R^3)}\|\rho-F(\bm{x},0)\|^{\frac{5}{12}}_{L^{\frac{5}{3}}(\R^3)}.
		\end{align*}
	\end{proposition}
	\begin{proof} We divide the proof into four steps. 
		
		{\bf Step 1. Existence of minimizer.} \eqref{1.13} implies %and $\beta(\bm{x},0)=0$ imply 
		$\Psi(\bm{x},s)\geq 0$. So 
		\[J(h)\geq \frac{1}{2}\left\|\nabla h(\bm{x}) \right\|^{2}_{L^2(\R^3)} -\int_{{\R^3}}|(\rho(t, \bm x)-F(\bm{x},0)) h|\,d\bm{x}\,.\]
		By H\"older's inequality,  Young's inequality and the Gagliardo-Nirenberg-Sobolev inequality we have
		\begin{align}\label{2.1}
			\begin{split}
				\int_{{\R^3}}|(\rho-F(\bm{x},0))h|d\bm{x}\leq &\left\|\rho-F(\bm{x},0) \right\|_{L^{\frac{6}{5}}(\R^3)}\left\|h \right\|_{L^6(\R^3)}\\
				\leq& \frac{1}{4}\|\nabla h(\bm{x})\|^{2}_{L^2(\R^3)}+C\left\|\rho-F(\bm{x},0) \right\|^{2}_{L^{\frac{6}{5}}(\R^3)}.
			\end{split}
		\end{align}
		Note that
		\[\|\rho-F(\bm{x},0)\|_{L^{\frac{6}{5}}(\R^3)}\leq \|\rho-F(\bm{x},0)\|_{L^1(\R^3)}^{\frac7{12}}\|\rho-F(\bm{x},0)\|_{L^{\frac{5}{3}}(\R^3)}^{\frac5{12}}<+\infty\,,\]
		due to the assumption on $\rho$ and the condition \eqref{1.14}. Then
		\begin{align}\label{2.2}
			\begin{split}
				J(h)%\geq& \frac{1}{2}\left\|\nabla h(\bm{x}) \right\|^{2}_{L^2(\R^3)} -\int_{{\R^3}}|(\rho(t, \bm x)-F(\bm{x},0)) h|\,d\bm{x}\\
				\geq&\frac{1}{2}\left\|\nabla h(\bm{x}) \right\|^{2}_{L^2(\R^3)}-\left\|\rho-F(\bm{x},0) \right\|_{L^{\frac{6}{5}}(\R^3)}\left\|h \right\|_{L^6(\R^3)} \\ \geq& \frac{1}{4}\|\nabla h(\bm{x})\|^{2}_{L^2(\R^3)}-C\left\|\rho-F(\bm{x},0) \right\|^{2}_{L^{\frac{6}{5}}(\R^3)}>-\infty.
			\end{split}
		\end{align}
		Thus there exists at least one minimizing sequence $\{h_{n}\}\subset\dot{W}^{1,2}(\R^3)$ for $J(h)$ such that
		\begin{align*}
			\lim\limits_{n\rightarrow\infty}J(h_n)=\inf_{\phi\in\dot{W}^{1,2}(\R^3)}J(\phi):=m\leq J(0)=0\,.
		\end{align*}
		%		Since $J(0)=0$ , the minimum value satisfies 
		%		\begin{align*}
			%			\lim\limits_{n\rightarrow\infty}J(h_n)=\inf_{\phi\in\dot{W}^{1,2}(\R^3)}J(\phi)=m\leq 0,
			%		\end{align*}
		With \eqref{2.2}, for sufficiently large $n$, we obtain
		\begin{align*}
			\|\nabla h_{n}(\bm{x})\|_{L^2(\R^3)}^2\leq& 4J(h_n)+C\left\|\rho-F(\bm{x},0) \right\|^{2}_{L^{\frac{6}{5}}(\R^3)}\\
			\leq & 4m+1+C\left\|\rho-F(\bm{x},0) \right\|^{2}_{L^{\frac{6}{5}}(\R^3)}. 
		\end{align*}
		Again by the Gagliardo-Nirenberg-Sobolev inequality we have
		\begin{align*}
			\|h_{n}(\bm{x})\|_{L^6}\leq C\|\nabla h_{n}(\bm{x})\|_{L^2}\leq C(m+1+\left\|\rho-F(\bm{x},0) \right\|^{2}_{L^{\frac{6}{5}}(\R^3)}).
		\end{align*}
		Thus %${h_{n}(\bm{x})}$ is uniformly bounded in $L^6(\R^3)$, ${\nabla h_{n}(\bm{x})}$ is uniformly bounded in $L^2(\R^3)$ and 
		there exists a function $h\in \dot{W}^{1, 2}(\R^n)$ such that we can extract a weakly convergent subsequence (still denoted by $h_{n}$) satisfying
		\begin{align*}
			h_{n}\rightharpoonup h \quad in \quad L^6(\R^3),\quad 	\nabla h_{n}\rightharpoonup \nabla h \quad in \quad L^2(\R^3).
		\end{align*}
		By the Rellich-Kondrachov theorem, for any bounded set $\Omega$ the sequence $h_{n}{\bm 1}_{\Omega}$ converges to $h{\bm 1}_{\Omega}$ strongly in $L^{p}(\R^3)$ for any $p < 6$. A diagonal argument yields (passing to a further subsequence) that $h_{n}\rightarrow h$ almost everywhere on $\R^3$.
		By weak lower semicontinuity of the norm, we have
		\begin{align*}
			\frac{1}{2}\int_{\R^3}|\nabla h(\bm{x})|^{2}d\bm{x}\leq \liminf\limits_{n\rightarrow\infty}\frac{1}{2}\int_{\R^3}|\nabla h_{n}(\bm{x})|^{2}d\bm{x}.
		\end{align*}
		By Fatou's lemma, we have
		\begin{align*}
			\int_{\R^3}\Psi(\bm{x},h)d\bm{x}\leq \liminf\limits_{n\rightarrow\infty}\int_{\R^3}\Psi(\bm{x},h_{n})d\bm{x}.
		\end{align*}
		Since $\rho-F(\bm{x},0)\in L^{\frac{6}{5}}(\R^3)$, weak convergence of $h_n$ gives
		\begin{align*}
			\int_{{\R^3}}\left( \rho-F(\bm{x},0)\right) hd\bm{x}=\lim_{n\rightarrow\infty}\int_{{\R^3}}\left(\rho-F(\bm{x},0) \right) h_{n}d\bm{x}.
		\end{align*}
		Combining these estimates, we obtain
		\begin{align*}
			\begin{split}
				&\frac{1}{2}\int_{\R^3}|\nabla h(\bm{x})|^{2}d\bm{x}+\int_{\R^3}\Psi(\bm{x},h) d\bm{x}-\int_{{\R^3}}\left(\rho-F(\bm{x},0) \right) hd\bm{x}\\\leq& \liminf\limits_{n\rightarrow\infty}\left(\frac{1}{2}\int_{\R^3}|\nabla h_{n}(\bm{x})|^{2}d\bm{x}+\int_{\R^3}\Psi(\bm{x},h_{n})d\bm{x}-\int_{{\R^3}}\left(\rho-F(\bm{x},0) \right) h_{n}d\bm{x} \right) \\
				=& \inf\limits_{\phi\in\dot{W}^{1,2}(\R^3)}J(\phi)=m,
			\end{split}
		\end{align*}
		and then $h(\bm{x})$ is a minimizer. The uniqueness of $h$ follows from the strict convexity of $J$.
		
		{\bf Step 2. Boundedness of the minimizer.}   Define \[ w(t,\bm{x})=\frac{1}{4\pi}\frac{1}{|\bm{x}|}*|\rho-F(\bm{x},0)|\geq 0.\] Then the Hardy-Littlewood-Sobolev inequality
		gives
		\begin{align*}
			\left\|w \right\|_{L^6(\R^3)} \leq &C\left\|\rho-F(\bm{x},0) \right\|_{L^\frac{6}{5}(\R^3)},\\
			\left\|\nabla w \right\|_{L^2(\R^3)} \leq & C\left\|\rho-F(\bm{x},0) \right\|_{L^\frac{6}{5}(\R^3)},
		\end{align*}
		then we have $w\in \dot{W}^{1,2}(\R^3)$. We further define
		\begin{align*}
			u(t, \bm{x}):=\min\left\lbrace h(t, \bm{x}), w(t, \bm{x})\right\rbrace. %=U(\bm{x})-d(\bm{x}) ,
		\end{align*}
		%		Define
		%		\begin{align*}
			%			d(\bm{x}):=\begin{cases}
				%				U(\bm{x})-W(\bm{x}), &U(\bm{x})>W(\bm{x})\\
				%				0,&U(\bm{x})\leq W(\bm{x})
				%			\end{cases}
			%		\end{align*}
		%		and 
		%		obviously, $d(\bm{x}), V(\bm{x})\in \dot{W}^{1,2}(\R^3)$ and $d(\bm{x})\geq 0$.\\		
		Then considering the difference $J(h)-J(u)$ and integrating by parts, we obtain
		\begin{align*}
			J(h)-J(u)=&\frac12\int_{{\R^3}}(|\nabla h|^2-|\nabla u|^2)\,d\bm{x}+\int_{{\R^3}}(\Psi(\bm{x},h)-\Psi(\bm{x},u))\,d\bm{x}\\
			&\quad-\int_{{\R^3}}\left(\rho-F(\bm{x},0) \right)(h-u)d\bm{x} \\
			=&\frac{1}{2}\int_{h\geq w}\left|\nabla (h-w) \right|^{2}d\bm{x}+\int_{h\geq w}\nabla w \cdot \nabla (h-w)d\bm{x}\\
			&\quad +\int_{h\geq w}\Psi(\bm{x},h)-\Psi(\bm{x},w)d\bm{x}-\int_{h\geq w}\left(\rho-F(\bm{x},0) \right) (h-w)d\bm{x}.
			%	=&\frac{1}{2}\int_{{\R^3}}\left|\nabla d(\bm{x}) \right|^{2}d\bm{x}+\int_{{\R^3}}\Psi(\bm{x},U(\bm{x}))-\Psi(\bm{x},V(\bm{x}))d\bm{x}+\int_{{\R^3}}\left( |\rho-F(\bm{x},0)|-\left(\rho-F(\bm{x},0) \right) \right) d(\bm{x})d\bm{x}\\\leq& 0,
		\end{align*}
		By the definition of $w$ we have
		\[\int_{\R^3}\nabla w\cdot\nabla\varphi d\bm x=\int_{\R^3}|\rho-F(\bm x, 0)|\varphi d\bm x\]
		for any $\varphi\in \dot{W}^{1, 2}(\R^3).$  Now $h, w\in \dot{W}^{1, 2}(\R^3)$ and then for
		\[\varphi=\begin{cases}
			h-w, \quad &h\geq w;\\
			0,\quad &h<w,
		\end{cases} \]
		we have $\varphi\in \dot{W}^{1, 2}(\R^3)\,.$ Thus,
		\[ \int_{h\geq w}\nabla w \cdot \nabla (h-w)d\bm{x}=\int_{\R^3}\nabla w\cdot\nabla\varphi d\bm x=\int_{h\geq w}|\rho-F(\bm x, 0)|(h-w) d\bm x \]
		and then 
		the remaining two terms are also nonnegative
		\begin{align*}
			&\int_{h\geq w}\nabla w \cdot \nabla (h-w)d\bm{x}-\int_{h\geq w}\left(\rho-F(\bm{x},0) \right) (h-w)d\bm{x}\\
			=& \int_{h\geq w}\left( |\rho-F(\bm{x},0)|-\left( \rho-F(\bm{x},0)\right) \right)(h-w) d\bm{x}\geq 0,
		\end{align*}
		By the monotonicity of $\Psi(\bm x, s)$ with respect to $s$, we also have
		\begin{align*}
			\int_{h\geq w}\Psi(\bm{x},h))-\Psi(\bm{x},w)d\bm{x}\geq 0,
		\end{align*}
		Therefore, we have $J(h)-J(u)\geq0.$ Since $h$ is the unique minimizer, we get $h=u$ almost everywhere  and then $h\leq w$ a.e.. Applying the same argument to $u=\max\{h, -w\}$ yields $h\geq -w$ almost everywhere. Consequently,
		\begin{align}\label{2.3}
			\left\|h \right\|_{L^\infty}\leq\left\|w \right\|_{L^\infty}\leq C \|\rho-F(\bm{x},0)\|^{\frac{1}{6}}_{L^1(\R^3)}\|\rho-F(\bm{x},0)\|^{\frac{5}{6}}_{L^{\frac{5}{3}}(\R^3)}
		\end{align}
		
		{\bf Step 3. The minimizer is a weak solution.} We shall first show the differentiability of the nonlinear functional
		\[I(h):=\int_{\R^3}\Psi(\bm{x},h) d\bm{x}\,.\]
		For any $\varphi\in C^{\infty}_{c}(\R^3)$, we have
		\begin{align*}
			\frac{I(h+\epsilon\varphi)-I(h)}{\epsilon}=&\int_{{\R^3}}\frac{\Psi(\bm{x},h+\epsilon\varphi)-\Psi(\bm{x},h)}{\epsilon}d\bm{x},\\
			=&\int_{{\R^3}}\varphi\int_{0}^{1}\beta(\bm{x},h+\theta \epsilon\varphi)d\theta d\bm x\,.
		\end{align*}
	where $\beta(\bm x, s)=F(\bm x, s)-F(\bm x, 0).$
		By \eqref{2.3} and conditions \eqref{1.14} and \eqref{1.10}, we have boundedness of $\int_0^1\beta(x, h+\theta\epsilon\varphi)$ when $\theta \epsilon\leq 1$.
		Hence, by the dominated convergence theorem we have
		\begin{align*}
			\lim\limits_{\epsilon\rightarrow0}\frac{I(h+\epsilon\varphi)-I(h)}{\epsilon}=\int_{{\R^3}}\varphi\beta(\bm{x},h)d\bm{x}.
		\end{align*}
		Since differentiability of the other terms of the functional $J(h)$ is standard, the obtained minimizer $h$ satisfies
		\begin{align}\label{weak-formula}
			\int_{\R^3}\nabla h\cdot\nabla\varphi\, d\bm x+\int_{\R^3}\beta(\bm x, h)\varphi\,d\bm x=\int_{{\R^3}}(\rho-F(\bm x, 0))\varphi\, d\bm x,
		\end{align}
		for any $\varphi\in C^{\infty}_{c}(\R^3)$, which is exactly the weak formulation of \eqref{possion} and the  Euler-Lagrange equation of $J(h)$.
		%		\begin{align*}
			%			-\Delta h+\beta(\bm{x},h)=\rho(t,\bm{x})-F(\bm{x},0),
			%		\end{align*}
		%		which is exactly   
		Thus  the minimizer $h$ is a weak solution $U$ to \eqref{possion}.
		
		{\bf Step 4. Energy estimate.}  From the weak formulation of the nonlinear equations and standard approximation, we can get that \eqref{weak-formula} holds for $\varphi=U\chi_R$, where $\chi_R$  is a smooth cut-off function taking 1 when $|\bm x|\leq R$, vanishing when $|\bm x|\geq 2R$  and $|\nabla\chi_R|\leq \frac CR$ for some constant $R$ and $C$. Thus, we have 
		\begin{align*}
			\int_{\R^3}\chi_R|\nabla U|^{2}d\bm{x}+\int_{\R^3}U\nabla U\cdot\nabla\varphi d\bm x+\int_{\R^3}\chi_RU\beta(\bm{x},U)d\bm{x}=\int_{\R^3}\chi_R(\rho-F(\bm{x},0))Ud\bm{x}.
		\end{align*}
	We remark that
	\begin{align*}
		\left|\int_{\R^3}U\nabla U\cdot\nabla\varphi d\bm x\right|\leq& \|\nabla U\|_{L^2(R\leq |\bm x|\leq 2R)}\|U\nabla\chi_R\|_{L^2((R\leq |\bm x|\leq 2R)}\\
		\leq & C\|\nabla U\|_{L^2(R\leq |\bm x|\leq 2R)}\|U\|_{L^6(R\leq |\bm x|\leq 2R)}\to 0\text{ as }R\to\infty.
	\end{align*}
		According to the definition of $\beta(\bm{x},s)$, we can obtain $U\beta(\bm{x},U)\geq 0$. Hence, letting $R\to0$, by Fatou's lemma, we get
		\begin{align}\label{L1-Ubeta}
			\begin{split}
					\|U\beta(\bm{x},U)\|_{L^1(\R^3)}+\left\|\nabla U \right\|^{2}_{L^2(\R^3)}\leq & \left\|\rho-F(\bm{x},0) \right\|_{L^{\frac{6}{5}}(\R^3)}\left\|U \right\|_{L^6(\R^3)}\\
				\leq &C\left\|\rho-F(\bm{x},0) \right\|_{L^{\frac{6}{5}}(\R^3)}\left\|\nabla U \right\|_{L^2(\R^3)}.
			\end{split}
		\end{align}
		Consequently,
		\begin{align*}
			&\left\|U \right\|_{L^6(\R^3)}+\left\|\nabla U \right\|_{L^2(\R^3)}\leq C \|\nabla U\|_{L^2(\R^3)}
			\leq C\left\|\rho-F(\bm{x},0) \right\|_{L^{\frac{6}{5}}(\R^3)}\\
			\leq & C\|\rho-F(\bm{x},0)\|^{\frac{7}{12}}_{L^1(\R^3)}\|\rho-F(\bm{x},0)\|^{\frac{5}{12}}_{L^{\frac{5}{3}}(\R^3)}.
		\end{align*}
		This completes the proof.
	\end{proof}

	%	Finally, we show that the bound for $U$ holds pointwise. 

	\begin{lemma}\label{l1-bound}
		Suppose that all the hypotheses of Proposition~\ref{lemma2.2} hold, and let $U$ be a weak solution to \eqref{possion} obtained in Proposition~\ref{lemma2.2}. Then 
		\begin{align*}
			\|F(\bm{x},U)\|_{L^1(\R^3)}\leq& 2\|F(\bm{x},0)\|_{L^{1}(\R^3)}+\|\rho\|_{L^1(\R^3)},\\
			\left\|F(\bm{x},U)\right\|_{L^\infty(\R^3)}\leq&
			2\left\|F(\bm{x},0) \right\|_{L^\infty(\R^3)}+ C_*(\|U\|_{L^\infty}).
			%						 \\
			%							\left\|\nabla F(\bm{x},U) \right\|_{L^\infty(\R^3)}\leq& C\left(1+\|\rho\|^{\frac{1}{3}}_{L^1(\R^3)}\|\rho\|^{\frac{2}{3}}_{L^\infty(\R^3)}+ \|F(\bm{x},U)\|^{\frac{1}{3}}_{L^{1}(\R^3)}\|F(\bm{x},U)\|^{\frac{2}{3}}_{L^\infty(\R^3)}\right)\,.
		\end{align*}
	\end{lemma}
	\begin{proof} Define a mollified sign function $S_{\varepsilon}(s)$ as
		\begin{align*}
			S_{\varepsilon}(s):=\begin{cases}
				-1, &s<-\varepsilon\,,\\
				\frac{s}{\varepsilon}, &|s|<\varepsilon\,,\\
				1, &s>\varepsilon,
			\end{cases}
		\end{align*}
		for any $R>0$ and $\varepsilon>0$. Hence $\chi_R S_{\varepsilon}(U)\in \dot{W}^{1,2}(\R^3)$, where $\chi_R$ is defined cut-off function as in the Step 4 of the proof for Proposition \ref{lemma2.2}. Testing \eqref{possion} with $\chi_R S_{\varepsilon}(U)$ gives
		\begin{align*}
			\int_{\R^3}(-\Delta U)\chi_R S_{\varepsilon}(U)d\bm{x}+\int_{\R^3}\beta(\bm{x},U)\chi_R S_{\varepsilon}(U)d\bm{x}=\int_{\R^3}(\rho-F(\bm{x},0))\chi_R S_{\varepsilon}(U)d\bm{x}\,,
		\end{align*}
	where we still denote $\beta(\bm x, U)=F(\bm x, U)-F(\bm x, 0).$
		An integration by parts yields
		\begin{align*}
			&\int_{\R^3}|\nabla U|^{2}\chi_R S'_{\varepsilon}(U)d\bm{x}+\int_{\R^3}\beta(\bm{x},U)\chi_R S_{\varepsilon}(U)d\bm{x}\\
			=&\int_{\R^3}(\rho-F(\bm{x},0))\chi_R S_{\varepsilon}(U)d\bm{x}-\int_{{\R^3}}\nabla U\cdot \nabla\chi_R S_{\varepsilon}(U)d\bm{x}.
		\end{align*}
		By the definition of $\chi_R$ and $S_\varepsilon$ and the interpolation inequality, we  have
		\begin{align*}
			\int_{{\R^3}}|\nabla U\cdot \nabla\chi_R S_{\varepsilon}(U)|d\bm{x}\leq&\int_{R\leq |\bm{x} |\leq 2R}|\nabla U|\frac{C}{R}\frac{|U|}{\varepsilon}d\bm{x}\\
			\leq &\frac{C}{\varepsilon}\left(\int_{R\leq |\bm{x} |\leq 2R}|\nabla U|^2d\bm x\right)^{\frac12}\left(\int_{R\leq |\bm{x} |\leq 2R}|U|^6d\bm{x}\right)^{\frac16}\,.
		\end{align*}
		Further by $\chi_R S'_{\varepsilon}(U)\geq 0$ we have
		\begin{align*}
			\begin{split}
				\int_{\R^3}\beta(\bm{x},U)\chi_R S_{\varepsilon}(U)d\bm{x}\leq& \frac{C}{\varepsilon}\left( \int_{R\leq|\bm{x}|\leq 2R}|\nabla U|^{2}d\bm{x}\right)^{\frac{1}{2}} \left( \int_{R\leq|\bm{x}|\leq 2R}| U|^{6}d\bm{x}\right)^{\frac{1}{6}}\\
				&\quad +\left\|\rho-F(\bm{x},0) \right\|_{L^1(\R^3)}.		\end{split}
		\end{align*}
		Due to the fact that $U\in L^6(\R^3)$ and $\nabla U\in L^2(\R^3)$, we get
		\begin{align*}
			\lim\limits_{R\to\infty}\int_{R\leq|\bm{x}|\leq 2R}|\nabla U|^{2}d\bm{x}=0,\quad 
			\lim\limits_{R\to\infty}\int_{R\leq|\bm{x}|\leq 2R}| U|^{6}d\bm{x}=0.
		\end{align*}
		So we  obtain
		\begin{align*}
			\lim\limits_{R\rightarrow+\infty}\int_{\R^3}\beta(\bm{x},U)\chi_R S_{\varepsilon}(U)d\bm{x}=\int_{\R^3}\beta(\bm{x},U) S_{\varepsilon}(U)d\bm{x}\leq \left\|\rho-F(\bm{x},0) \right\|_{L^1(\R^3)}.
		\end{align*}
		Since $\beta(\bm{x},U)$ and $S_{\varepsilon}(U)$ have the same sign and $\beta(\bm{x},U)S_{\varepsilon}(U)$ increases with respect to $\varepsilon$,  we can apply the monotone convergence theorem to derive
		\begin{align*}
			\lim\limits_{\varepsilon\rightarrow0}	\int_{\R^3}\beta(\bm{x},U)S_{\varepsilon}(U)d\bm{x}=\int_{\R^3}|\beta(\bm{x},U)|d\bm{x}\leq \left\|\rho-F(\bm{x},0) \right\|_{L^1(\R^3)}.
		\end{align*}
		The identity $F(\bm{x},U)=F(\bm{x},0)+\beta(\bm{x},U)$ then implies
		\begin{align*}
			\left\|F(\bm{x},U) \right\|_{L^1(\R^3)}\leq 2\left\| F(\bm{x},0)\right\|_{L^1(\R^3)}+\left\|\rho \right\|_{L^1(\R^3)}  , 
		\end{align*}
		By the condition \eqref{1.10} and Proposition~\ref{lemma2.2}, we obtain
		\begin{align*}
			\left\|F(\bm{x},U)\right\|_{L^\infty(\R^3)}\leq 2\left\|F(\bm{x},0) \right\|_{L^\infty(\R^3)}+C_*(\|U\|_{L^\infty}).
		\end{align*}
		%	For $\nabla F(\bm{x},U)$ we have
		%	\begin{align*}
			%		\nabla F(\bm{x},U)=\nabla_{\bm{x}}F(\bm{x},U)+\partial_{s}F(\bm{x},U)\nabla U,
			%	\end{align*}
		%	the preceding field bounds imply
		%	\begin{align*}
			%		\left\|\nabla F(\bm{x},U) \right\|_{L^\infty(\R^3)}\leq C_{R}\left(1+\|\rho\|^{\frac{1}{3}}_{L^1(\R^3)}\|\rho\|^{\frac{2}{3}}_{L^\infty(\R^3)}+ \|F(\bm{x},U)\|^{\frac{1}{3}}_{L^{1}(\R^3)}\|F(\bm{x},U)\|^{\frac{2}{3}}_{L^\infty(\R^3)}\right) ,
			%	\end{align*}
		%	here $C_{R}$ depends only on $\left\|F(\bm{x},0) \right\|_{L^1(\R^3)} $, $\left\|F(\bm{x},0)\right\|_{L^\frac{5}{3}(\R^3)} $, $\left\|\rho(\bm{x}) \right\|_{L^1(\R^3)} $ and $\left\|\rho(\bm{x}) \right\|_{L^\frac{5}{3}(\R^3)} $.
	\end{proof}
	%	 Interior $L^p$ estimation on $B_{n}(0)$, $n=1,2,3...$ give
	%	\begin{align*}
		%		\left\|U \right\|_{W^{2,p}(B_{n}(0))}\leq C\left(\left\|U \right\|_{L^{p}(B_{2n}(0))}+\left\|\rho-F(\bm{x},0)-\beta(\bm{x},U) \right\|_{L^{p}(B_{2n}(0))} \right)  
		%	\end{align*}
	%	taking $p=\frac{5}{3}$ and applying the Sobolev embedding theorem, we
	%	obtain
	%	\begin{align*}
		%		W^{2,\frac{5}{3}}(B_{n}(0))\hookrightarrow C^{0,\frac{1}{5}}(B_{n}(0)),
		%	\end{align*}
	%	hence $U\in C(B_{n}(0))$, $n=1,2,3...$, so $U\in C(\R^3)$ and the bound for $U$ holds at every point.

	Next we decompose the obtained weak solution to \eqref{possion} into two functions:
	\begin{align*}
		U=\overline{U}+\widehat{U},
	\end{align*}
	where
	\begin{align*}
		-\Delta \overline{U}=\rho,	\quad \lim_{|\bm{x}|\rightarrow\infty}\overline{U}(\bm{x})=0,
	\end{align*}
	and
	\begin{align*}
		\widehat{U}=U-\overline{U}.
	\end{align*}
	Then $\widehat{U}$  satisfies
	\begin{align*}
		\Delta \widehat{U}=F\left( \bm{x},\overline{U}+\widehat{U}\right).
	\end{align*}
	Accordingly, we also decompose the electric field 
	\begin{align*}
		\bm{E}=\overline{\bm{E}}+\widehat{\bm{E}},
	\end{align*}  
	with
	\begin{align*}
		\overline{\bm{E}}=-\nabla \overline{U},\quad\widehat{\bm{E}}=-\nabla \widehat{U}.
	\end{align*}
	Then
	\begin{align*}
		\overline{\bm{E}}(t,\bm{x})=-\int_{\R^3}\nabla_{\bm{x}}G(\bm{x}-\bm{y})\rho(t,\bm{y})d\bm{y},
	\end{align*}
	where $G(\bm{x})=\frac{1}{4\pi}\frac{1}{|\bm{x}|}$. For the linear part $\overline E$, we obtain sharper estimates.
	\begin{lemma}\label{lemma2.1}
		Suppose that all the hypotheses of Proposition~\ref{lemma2.2} hold, and let $U$ be a weak solution to \eqref{possion} obtained in Proposition~\ref{lemma2.2}. Let $\overline{U},\,\overline{E}$ be defined as above. Then
		\begin{align*}
			\|\overline{U}\|_{L^{\infty}(\R^3)} \leq& C\|\rho\|^{\frac{1}{6}}_{L^1(\R^3)}\|\rho\|^{\frac{5}{6}}_{L^{\frac{5}{3}}(\R^3)},\\
			\|\overline{U}\|_{L^{\infty}(\R^3)} \leq &C\|\rho\|^{\frac{2}{3}}_{L^{1}(\R^3)}\|\rho\|^{\frac{1}{3}}_{L^\infty(\R^3)},\\
			\|\overline{\bm{E}}\|_{L^{\infty}(\R^3)} \leq& C\|\rho\|^{\frac{1}{3}}_{L^1(\R^3)}\|\rho\|^{\frac{2}{3}}_{L^\infty(\R^3)},\\
			\|\overline{\bm{E}}\|_{L^{2}(\R^3)} \leq& C\|\rho\|^{\frac{7}{12}}_{L^1(\R^3)}\|\rho\|^{\frac{5}{12}}_{L^{\frac{5}{3}}(\R^3)}.
		\end{align*}
	\end{lemma}
	\begin{proof} 
		A direct calculation gives
		\begin{align*}
			|\overline{U}|\leq\frac{1}{4\pi}\int_{\R^3}\frac{\rho(\bm{y})}{|\bm{x}-\bm{y}|} d\bm{y},\quad			|\overline{\bm{E}}|\leq\frac{1}{4\pi}\int_{\R^3}\frac{\rho(\bm{y})}{|\bm{x}-\bm{y}|^2} d\bm{y}.
		\end{align*}
		Classical estimates (see~\cite{Glassey,Rein2007}) give the stated bounds. Moreover, Theorem 4.5.3 in~\cite{HormanderL} with $n=3, \alpha=\frac{3}{2}$ and $q=2$ implies
		\begin{align*}
			\|\overline{\bm{E}}\|_{L^2}\leq C\|\rho\|_{L^\frac{6}{5}(\R^3)}\leq C\|\rho\|^{\frac{7}{12}}_{L^1(\R^3)}\|\rho\|^{\frac{5}{12}}_{L^{\frac{5}{3}}(\R^3)}.
		\end{align*}
	\end{proof}

	\begin{lemma}\label{lemma2.3}
		Suppose that all the hypotheses of Proposition~\ref{lemma2.2} hold, and let $U$ be a weak solution to \eqref{possion} obtained in Proposition~\ref{lemma2.2}. Let $\widehat U, \widehat E$ be defined as above. Then
		\begin{align*}
			\|\widehat{U}\|_{L^\infty(\R^3)}\leq &C\|F(\bm{x},U)\|^{\frac{2}{3}}_{L^{1}(\R^3)}\|F(\bm{x},U)\|^{\frac{1}{3}}_{L^\infty(\R^3)},\\
			\|\widehat{\bm{E}}\|_{L^\infty(\R^3)}\leq & C\|F(\bm{x},U)\|^{\frac{1}{3}}_{L^1(\R^3)}\|F(\bm{x},U)\|^{\frac{2}{3}}_{L^\infty(\R^3)},
		\end{align*}		
	\end{lemma}
	\begin{proof}
		
		Since $\widehat{U}(\bm{x})$ satisfies $	\Delta \widehat{U}=F\left( \bm{x},\overline{U}+\widehat{U}\right)=F(\bm x, U)$, using an argument similar to that of Lemma~\ref{lemma2.1}, we can also obtain the conclusion.
		%		\begin{align*}
			%			\left\| \widehat{U}(\bm{x})\right\|_{L^\infty(\R^3)}\leq  C\|F(\bm{x},U)\|^{\frac{2}{3}}_{L^{1}(\R^3)}\|F(\bm{x},U)\|^{\frac{1}{3}}_{L^\infty(\R^3)},
			%		\end{align*}
		%		and
		%		\begin{align*}
			%			\left\| \nabla\widehat{U}(\bm{x})\right\|_{L^\infty(\R^3)}=\left\|\widehat{\bm{E}} \right\|_{L^\infty(\R^3)} \leq  C\|F(\bm{x},U)\|^{\frac{1}{3}}_{L^{1}(\R^3)}\|F(\bm{x},U)\|^{\frac{2}{3}}_{L^\infty(\R^3)}.
			%		\end{align*}
		
	\end{proof}

	\begin{lemma}[\cite{Glassey}]\label{lemma2.4} Suppose that all the hypotheses of Proposition~\ref{lemma2.2} hold, and let $U$ be a weak solution to \eqref{possion} obtained in Proposition~\ref{lemma2.2}. Let $\overline E, \widehat E$ be defined as above. Additionally, assume  $\rho(t,\bm{x})\in L^\infty(\R^3)\cap L^1(\R^3)\cap {Lip}_{\bm x}(\R^3)$, then
		\begin{align*}
			\|\nabla_{\bm{x}}\overline{\bm{E}}\|_{L^{\infty}(\R^3)}\leq& C\Big(\|\rho\|_{L^\infty(\R^3)}\ln(1+\|Lip_{\bm{x}}\rho\|_{L^\infty(\R^3)} )+\|\rho\|_{L^\infty(\R^3)}+\|\rho\|_{L^1(\R^3)}+1\Big),\\
			\|\nabla_{\bm{x}}\widehat{\bm{E}}\|_{L^{\infty}(\R^3)}\leq& C\Big(\|F(\bm{x},U)\|_{L^\infty(\R^3)}\ln(1+\|\nabla F(\bm{x},U)\|_{L^\infty(\R^3)})\\
			&\qquad +\|F(\bm{x},U)\|_{L^\infty(\R^3)}+\|F(\bm{x},U)\|_{L^1(\R^3)}+1\Big),
		\end{align*}
		%	where $$Lip_{\bm x}f(t,\cdot):=\sup\limits_{\bm{x}\neq\bm{y}}\frac{|f(t,\bm{x},\bm{v})-f(t,\bm{y},\bm{v})|}{|\bm{x}-\bm{y}|}.$$
	\end{lemma}
	\bigskip
	
	\section{Local existence}\label{s-local}
	In this section, we  will apply Schauder's fixed point theorem to show the local existence of classical solutions to the Cauchy problem \eqref{1.5}.
	\begin{theorem}\label{th-3.1}
		Assume all the conditions in Theorem~\ref{main1.1} hold. Then there exists a constant $\delta>0$ such that the Cauchy problem \eqref{1.5} admits a classical solution for $t\in(0, \delta)$.
		%		 Moreover, for any finite $T>0$ the obtained solution globally exists in $[0, T]\times\R^3\times\R^3$ provided that
		%		\begin{align*}
			%			\Theta(t):=\sup_{\bm{x},\bm{v}}\int_{0}^{t}\left| \bm{E}(s,X(s))\right| ds\leq C(T).		\end{align*}
		
	\end{theorem}
	\begin{proof} %We will apply Schauder fixed-point theorem to show it. %prove the local existence of the solutions for system \eqref{1.5}. 
		We divide the proof into four steps. 
		
		{\bf Step 1. Solution space.} Denote
		\[\omega(t,\bm{x},\bm{v})=\frac{1}{\left(1+\left|\bm{v}-\frac{\bm{x}}{t+\alpha} \right|  \right)^\gamma },\quad  f[\bm{x},\bm{y}]:=\frac{|f(t,\bm{x},\bm{v})-f(t,\bm{y},\bm{v})|}{|\bm{x}-\bm{y}|}\] and define the function space
		\begin{equation*}
			\begin{aligned}
				\mathcal{S}:=\biggl\{
				&\tilde{f}\in C_{b}([0,\delta]\times\R^3\times\R^3;\R) : 0\leq \tilde{f}\leq
				L\omega(t,\bm{x},\bm{v}),\,\,\left\|\tilde{f} \right\|_{L^1(\R^3\times\R^3)}\leq \left\|f_{0} \right\|_{L^1(\R^3\times\R^3)},\\
				&\quad \left\|\tilde{f} \right\|_{L^\infty(\R^3\times\R^3)}\leq \left\|f_{0} \right\|_{L^\infty(\R^3\times\R^3)},\,\,
				\tilde{f}[\bm{x},\bm{y}] \leq L\int_{0}^{1}\omega(t,\bm{x}+(\bm{y}-\bm{x})\theta,\bm{v})d\theta,  
				\gamma>3\biggr\}\,,
			\end{aligned}
		\end{equation*}
		where $L$ is a constant to be fixed depending on $ L_0$ and $\gamma$. % $\left\|\tilde{f} \right\|_{ \mathcal{S}}=\sup\limits_{t,\bm{x},\bm{v}}\left| \tilde{f}(t,\bm{x},\bm{v})\right| $,
		%$K=2^{\gamma}(K_{0}+1)$ and $L=2^{\gamma+1}(L_{0}+1)$.\\
		We first show that $f_0(\bm{x}-t\bm{v},\bm{v})\in \mathcal{S}$ by taking $\delta$ small. In fact, from \eqref{1.14}, we have
		\[0\leq f_0(\bm x-t\bm v,v)\leq \frac{L_0}{(1+|\bm v-\frac{\bm x-t\bm v}{\alpha}|)^{\gamma}}=\frac{L_0}{(1+\frac{t+\alpha}{\alpha}|\bm v-\frac{\bm x}{\alpha+t}|)^{\gamma}}\leq \frac{L}{(1+|\bm v-\frac{\bm x}{t+\alpha}|)^{\gamma}}\,,\]
		for some constant $L$ if $t\leq\delta$ is small enough. $L^1$ and $L^\infty$ bounds of $f_0(\bm x-t\bm v,\bm v)$ follow directly from those of $f_0.$ Hence, $ \mathcal{S}$ is  non-empty. The convexity and closedness of $ \mathcal{S}$ in $C_{b}([0,\delta]\times\R^3\times\R^3;\R)$ can also be obtained from the definitions.
		
		Define the mapping
		\begin{align*}
			 \mathcal{T}:\tilde{f}\mapsto f,\quad f:=f_{0}\left(X(0),V(0) \right),
		\end{align*}
		where $X(s)$ and $V(s)$ satisfy the characteristic system
		\begin{align}\label{3.2}
			\begin{cases}
				\dot{X}(s;t,\bm{x},\bm{v})=V(s;t,\bm{x},\bm{v})& \quad X(t;t,\bm{x},\bm{v})=\bm{x},\\
				\dot{V}(s;t,\bm{x},\bm{v})=\bm{E}_{\tilde{f}}\left( s,X(s)\right) & \quad V(t;t,\bm{x},\bm{v})=\bm{v},
			\end{cases}
		\end{align}
		with
		\begin{align*}
			\bm{E}_{\tilde{f}}(t,\bm{x})=-\nabla_xU_{\tilde{f}}, \quad  \rho_{\tilde{f}}(t,\bm{x})=\int_{\R^3}\tilde{f}(t,\bm{x},\bm{v})d\bm{v}.
			%\overline{\bm{E}}_{\tilde{f}}(t,\bm{x})+\widehat{\bm{E}}_{\tilde{f}}(t,\bm{x}),\quad 
		\end{align*}
		Here $U_{\tilde{f}}$ satisfies the nonlinear Poisson equation 
		\[\Delta U_{\tilde{f}}=F(x, U_{\tilde{f}})-\rho_{\tilde{f}}\text{ and } U_{\tilde{f}}\to 0 \text{ as }|x|\to\infty.\]
		Then with the $C^1$ property of $f_0$ we have
		\begin{align*}
			\partial_t f+\bm{v}\cdot\nabla_{\bm{x}} f+\bm{E}_{\tilde{f}}\cdot\nabla_{\bm{v}} f=0.
		\end{align*}
		
		Note that from the definition of $ \mathcal{S}$, it is easy to see $\rho_{\tilde{f}}\in L^1(\R^3).$ We can also derive  
		\begin{align}
			\rho_{\tilde f}\leq \int_{\R^3}\frac{L}{(1+|\bm v-\frac{\bm x}{t+\alpha}|)^{\gamma}} d\bm v=\int_{\R^3}\frac{L}{(1+|\bm v|)^\gamma}d\bm v\leq CL.\label{rho-bound}
		\end{align}
		So
		$
		\rho_{\tilde{f}}\in L^{1}(\R^3)\cap C_{b}([0;\delta];\R^3)$
		and then
		\begin{align*}
			\left\|\rho_{\tilde{f}}(t,\bm{x}) \right\|_{L^\frac{5}{3}}\leq \left\|\rho_{\tilde{f}}(t,\bm{x}) \right\|_{L^\infty}^{\frac{2}{5}} \left\|\rho_{\tilde{f}}(t,\bm{x}) \right\|_{L^1}^{\frac{3}{5}}\leq CL.
		\end{align*}
		Proposition~\ref{lemma2.2}  tells us $U_{\tilde f}$ is well defined for any $\tilde f\in \mathcal{S}$ and $
		U_{\tilde{f}}\in L^{\infty}(\R^3).$ Besides, \begin{align}\label{3.1}
			Lip_{\bm{x}} \rho_{\tilde{f}} \leq L\int_{0}^{1}\int_{{\R^3}}\omega(t,\bm{x}+(\bm{y}-\bm{x})\theta,\bm{v})d\bm{v}d\theta\leq CL.
		\end{align}
		so $\rho_{\tilde{f}}\in L^\infty_{t, \bm x}([0,\delta]\times\R^3)\cap Lip_{\bm x}(\R^3)$. Lemmas \ref{lemma2.1}--\ref{lemma2.4} further imply 
		\begin{equation}\label{e-bound}
			|\bm{E}_{\tilde{f}}|+|\partial_{\bm x}\bm E_{\tilde f}|\leq C(L).
		\end{equation}
		i.e., $\bm E_{\tilde f}\in C([0,\delta];C_{b}^1(\R^3))$. 
		%	
		%		For completeness, time continuity of the field follows from continuity of the input and the common velocity majorant: on bounded spatial sets, dominated convergence gives continuity of the density. For convergence in the uniform norm of the input, the weighted interpolation estimate below gives uniform convergence of the densities; the common mass bound and the potential/field stability estimates then give uniform convergence of the fields. The same argument applied to time slices yields time continuity. The uniform spatial Lipschitz bound therefore defines a classical characteristic flow.
		
		{\bf Step 2. Proving $ \mathcal{T}(\tilde f)\in  \mathcal{S}.$ } We show $f= \mathcal{T}(\tilde f)$ satisfies all the properties of the functions in $ \mathcal{S}.$
		
		(1) By the definition of $f$,
		\begin{align*}
			\left\|f \right\|_{L^1(\R^3\times\R^3)} =\int_{{\R^3}\times{\R^3}}\left|f_{0}\left(X(0),V(0) \right)  \right|d\bm{v}d\bm{x}.
		\end{align*} 
		A straightforward calculation gives
		$\left| \frac{\partial(X,V)}{\partial(\bm{x},\bm{v})}\right|=1 $. Changing variables then yields
		\begin{align*}
			\left\|\rho \right\|_{L^1(\R^3)}= \left\|f \right\|_{L^1(\R^3\times\R^3)}=\left\|f_{0} \right\|_{L^1(\R^3\times\R^3)}.
		\end{align*}

		(2) For convenience, for any $s\in[0, \delta],$ denote 
		\[V(s):=V(s; t, \bm{x}, \bm{v}),\quad X(s):=X(s; t, \bm{x}, \bm{v}).\]
		Differentiating gives
		\begin{align}\label{3.3}
			\frac{d}{ds}\left[ (s+\alpha)V(s)-X(s)\right] =(s+\alpha)\bm{E}_{\tilde{f}}(s,X(s)).
		\end{align}
		Integrating over $s\in [0, t]$ yields
		\begin{align}\label{3.4}
			(t+\alpha)V(t)-X(t)-\alpha V(0)+X(0)=\int_0^t(s+\alpha)\bm{E}_{\tilde{f}}(s,X(s))ds,
		\end{align}
		and hence
		\begin{align}\label{3.5}
			V(t)-\frac{X(t)}{t+\alpha}= \frac{\alpha V(0)-X(0)}{t+\alpha}+\int_{0}^{t}\frac{(s+\alpha)}{t+\alpha}\bm{E}_{\tilde{f}}(s,X(s))ds.
		\end{align}
		Thus
		\begin{align}\label{3.6}
			\begin{split}
				\left|\bm{v}-\frac{\bm{x}}{t+\alpha} \right| \leq \left|V(0)-\frac{X(0)}{\alpha}\right|+\int_{0}^{t}\left| \bm{E}_{\tilde{f}}(s,X(s))\right| ds.
			\end{split}
		\end{align}
		By Lemma~\ref{lemma2.1} and Lemma~\ref{lemma2.3}, we choose a small constant $t_1$, depending on $ \left\| f_{0}\right\|_{L^1}$, $\left\|F(\bm{x},0) \right\|_{L^1}$, $\left\|F(\bm{x},0) \right\|_{L^\infty}$, $L_{0}$ and $\gamma$ such that 
		\begin{align}\label{3.7}
			\int_{0}^{t}\left| \bm{E}_{\tilde{f}}(s,X(s))\right|ds\leq 1,
		\end{align}
		whenever $t\leq t_1$. Consequently, \eqref{3.6} and \eqref{3.7} give
		\begin{align}\label{3.8}
			\left|V(0)-\frac{X(0)}{\alpha}\right|\geq \left|\bm{v}-\frac{\bm{x}}{t+\alpha} \right|-\Theta(t)\geq\left|\bm{v}-\frac{\bm{x}}{t+\alpha} \right|-1.
		\end{align}
		We then  bound $f$ as follows:
		\begin{align*}
			f(t,\bm x,\bm v) =&f_{0}\left( X(0),V(0)\right) \leq \frac{L_{0}}{\left(1+\left|V(0)-\frac{X(0)}{\alpha} \right|  \right)^{\gamma} }\leq  \frac{L}{\left(1+\left|\bm{v}-\frac{\bm{x}}{t+\alpha} \right|  \right)^{\gamma}},
		\end{align*}
		for some constant $L$ depending on $L_0$ and $\gamma.$
		
		(3) To estimate the Lipschitz seminorm of $f,$ we use the chain rule and \eqref{3.8} to get
		\begin{align}\label{3.9}
			\begin{split}
				\left| \nabla_{\bm x}f\right|	&\leq |\nabla f_{0}(X(0), V(0))(|\partial_{\bm{x},\bm{v}}X(0)|+|\partial_{\bm{x},\bm{v}}V(0)|)\\&\leq \frac{L_{0}}{\left(1+\left|V(0)-\frac{X(0)}{\alpha} \right|  \right)^{\gamma} } (|\partial_{\bm{x},\bm{v}}X(0)|+|\partial_{\bm{x},\bm{v}}V(0)|)\\&\leq \frac{CL_0}{\left(1+\left|\bm{v}-\frac{\bm{x}}{t+\alpha} \right|  \right)^{\gamma}}(|\partial_{\bm{x},\bm{v}}X(0)|+|\partial_{\bm{x},\bm{v}}V(0)|).
			\end{split}
		\end{align}
		 So we require bounds for the derivatives of $X(0)$ and $V(0).$ Differentiating the characteristic system with respect
		to $\bm{x}$ and $\bm{v}$ yields the following equations
		\begin{align*}
			\begin{split}
				&\frac{d}{ds}\partial_{\bm{x}}X(s;t,\bm{x},\bm{v})=\partial_{\bm{x}}V(s;t,\bm{x},\bm{v})  \qquad \partial_{\bm{x}}X(t;t,\bm{x},\bm{v})=id,\\
				&\frac{d}{ds}\partial_{\bm{x}}V(s;t,\bm{x},\bm{v})=\partial_{\bm x}\bm{E}_{\tilde{f}}(s,X(s))\partial_{\bm{x}}X(s;t,\bm{x},\bm{v})   \qquad \partial_{\bm{x}}V(t;t,\bm{x},\bm{v})=0,
			\end{split}
		\end{align*}
		and
		\begin{align*}
			\begin{split}
				&\frac{d}{ds}\partial_{\bm{v}}X(s;t,\bm{x},\bm{v})=\partial_{\bm{v}}V(s;t,\bm{x},\bm{v})  \qquad \partial_{\bm{v}}X(t;t,\bm{x},\bm{v})=0,\\
				&\frac{d}{ds}\partial_{\bm{v}}V(s;t,\bm{x},\bm{v})=\partial_{X}\bm{E}_{\tilde{f}}(s,X(s))\partial_{\bm{v}}X(s;t,\bm{x},\bm{v})   \qquad \partial_{\bm{v}}V(t;t,\bm{x},\bm{v})=id.
			\end{split}
		\end{align*}
		Integrating the above four equations further gives
		\begin{align*}
			|\partial_{\bm{x},\bm{v}}X|+|\partial_{\bm{x},\bm{v}}V|\leq C+\int_{s}^{t}(1+\|\partial_{\bm{x}}\bm{E}_{\tilde{f}}(\zeta)\|_{L^{\infty}})(|\partial_{\bm{x},\bm{v}}X|+|\partial_{\bm{x},\bm{v}}V|)d\zeta.
		\end{align*}
		Gronwall's inequality yields
		\begin{align}\label{3.10}
			|\partial_{\bm{x},\bm{v}}X(0)|+|\partial_{\bm{x},\bm{v}}V(0)|\leq& \exp\left( \int_{0}^{t}1+||\partial_{\bm{x}}\bm{E}_{\tilde{f}}(\zeta)||_{L^{\infty}}d\zeta\right) \notag\\
			\leq& \exp(C(L_0)t),
		\end{align}
		where we have used \eqref{e-bound}.
		Substituting this bound into \eqref{3.9}, we have
		\begin{align}\label{3.11}
			\left| \nabla_{\bm x}f\right|\leq \frac{CL_0}{\left(1+\left|\bm{v}-\frac{\bm{x}}{t+\alpha} \right|  \right)^{\gamma}}\exp\left(C(L_0)t\right). 
		\end{align}
		Choose $t_2$ depending on $\left\| f_{0}\right\|_{L^1}$, $\left\|F(\bm{x},0) \right\|_{L^1}$, $\left\|F(\bm{x},0) \right\|_{L^\infty}$, $L_{0}$ and $\gamma$ sufficiently
		small such that % the stated exponential factor is bounded by $2^{\gamma}L_{0}exp\left(C\int_{0}^{t}\left[ \ln\left( 1+L \right) +1\right] d\zeta\right)\leq 2^{\gamma+1}L_{0}\leq L$ for $t\leq t_2$. Then 
		\begin{equation}\label{fx}
			\left| \nabla_{\bm x}f\right|\leq \frac{L}{\left(1+\left|\bm{v}-\frac{\bm{x}}{t+\alpha} \right|  \right)^{\gamma}},
		\end{equation}
		for some constant $L$ and  any $t\leq t_2$.  Then we have 
		\begin{align*}
			f[\bm x, \bm y]\leq \int_{0}^{1}|\nabla_{x}f(t,\bm{x}+(\bm{y}-\bm{x})\theta,\bm{v})|d\theta\leq L\int_{0}^{1}\omega(t,\bm{x}+(\bm{y}-\bm{x})\theta,\bm{v})d\theta.
		\end{align*}
		Combining (1)--(3), we conclude that $ \mathcal{T}$ maps $ \mathcal{S}$ into itself.
		
		%	Similarly, the chain rule gives		
		%		\begin{align*}
			%			\partial_{\bm{v}}f=\partial_{X}f_{0}\partial_{\bm{v}}X+\partial_{V}f_{0}\partial_{\bm{v}}V,
			%		\end{align*}
		%		hence we have
		%		\begin{align}\label{3.12}
			%			\left| \nabla_{\bm{v}}f\right| \leq \left\|f_{0} \right\|_{C^1}\left( \left\|\partial_{\bm{x},\bm{v}}X(0) \right\|_{L^\infty}+ \left\|\partial_{\bm{x},\bm{v}}V(0) \right\|_{L^\infty}\right)<+\infty,
			%		\end{align}
		%		thus $f$ has the stated regularity $f\in C([0,\delta], C^{1}(\R^3\times\R^3))\cap L^1(\R^3\times\R^3)$ and $ \mathcal{T}  \mathcal{S} \in  \mathcal{S}$.\\
		
		{\bf Step 3. Relative compactness of the image $ \mathcal{T} \mathcal{S}$ in $C_b([0,\delta]\times\R^3\times\R^3)$.} 
		
		Obviously, for any $f\in  \mathcal{T}  \mathcal{S}$, we have $\left\|f \right\|_{L^\infty(\R^3\times\R^3)}\leq \left\|f_{0} \right\|_{L^\infty(\R^3\times\R^3)}$, so $ \mathcal{T}  \mathcal{S}$ is uniformly bounded. Using \eqref{3.10} and the chain rule
		\[\partial_{\bm{v}}f=\partial_{\bm x}f_{0}\partial_{\bm{v}}X+\partial_{\bm v}f_{0}\partial_{\bm{v}}V,\]
		we obtain uniform boundedness of $\partial_{\bm{v}} f$. By uniform boundedness of $\partial_{\bm x}f$ from \eqref{fx} and 
		\begin{align*}
			\partial_{t}f=-\bm{v}\cdot \nabla_{\bm{x}}f-\bm{E}_{\tilde{f}}\cdot\nabla_{\bm{v}}f
		\end{align*}
		we further obtain uniform boundedness of $\partial_tf$ on any compact subset of $[0,\delta]\times\R^3\times\R^3$ Therefore, for any $f\in  \mathcal{T} \mathcal{S}$, it is equicontinuous on any compact subset of $[0,\delta]\times\R^3\times\R^3$. 
		
		Next we show the uniform decay of any $f\in \mathcal{T} \mathcal{S},$ i.e. 
		\[\lim\limits_{r\to\infty}\sup_{\tilde f\in \mathcal{S}}\sup_{|\bm x|+|\bm v|\geq r} \mathcal{T}(\tilde f)=0\,.\]	
		%		(ii)Set
		%		\begin{align*}
			%			K_{R}=[0, \delta]\times\overline{B_{R}}\times \overline{B_{R}}
			%		\end{align*}
		%		estimates \eqref{3.11} and \eqref{3.12} give the
		%		bound for the spatial and velocity derivatives 
		%		\begin{align*}
			%			|\nabla_{\bm{x}}f|+	|\nabla_{\bm{v}}f|\leq C.
			%		\end{align*}
		%		Equation \eqref{1.5} also gives  
		%		
		%	then we have
		%		\begin{align*}
			%			|	\partial_{t}f|\leq C_{R}
			%		\end{align*}
		%	on $K_{R}$. Therefore, the restrictions of $ \mathcal{T}  \mathcal{S}$ to $K_R$ are  By the Arzelà-Ascoli theorem, we can conclude that $ \mathcal{T}  \mathcal{S}|_{K_{R}}$ is sequentially compact.\\
		In fact, by \eqref{3.2} and \eqref{e-bound}, we have
		\begin{align}\label{3.13}
			\left| V(s)-\bm{v}\right|\leq \int_{s}^{t}\left|\bm{E}_{\tilde{f}}\left( \mathcal{T}, X(\tau) \right)  \right|d\tau\leq C(L)\delta\,. 
		\end{align}
		From \eqref{3.2} we also have
		\begin{align*}
			X(0)=\bm{x}-\int_{0}^{t}V(s)ds,
		\end{align*}
		which then implies
		\begin{align}\label{3.14}
			\left|X(0)-(\bm{x}-t\bm{v}) \right|\leq \int_{0}^{t}\left| V(s)-\bm{v}\right|ds\leq C(L)\delta^2.
		\end{align}
		So using 
		\begin{align*}
			\left|\bm{x} \right|+ \left|\bm{v} \right|\leq (t+1)\left(\left|\bm{x}-t\bm{v} \right|+ \left|\bm{v} \right| \right).
		\end{align*}
		we have
		\begin{align*}
			|X(0)|+|V(0)|\geq&|\bm x-t\bm v|-|X(0)-(\bm x-t\bm v)|+|\bm v|-|V(0)-\bm v|\\
			\geq& |\bm x-t\bm v|+|\bm v|-C( L_0)(\delta+\delta^2)\\
			\geq&\frac{|\bm x|+|\bm v|}{t+1}-C( L_0)\delta\\
			\geq&\frac{|\bm x|+|\bm v|}{1+\delta}-C( L_0)\delta.
		\end{align*}
		%		 Combining the triangle
		%		inequality with the position, \eqref{3.13} and \eqref{3.14} gives
		%		\begin{align}\label{3.16}
			%			\left|\left(X(0),V(0) \right)  \right|\geq\left|\left(\bm{x}-t\bm{v},\bm{v} \right)  \right|-\left|\left(X(0),V(0) \right) -\left(\bm{x}-t\bm{v},\bm{v} \right) \right| 
			%		\end{align}
		%	and
		%		\begin{align}\label{3.17}
			%			\left|\left(X(0),V(0) \right) -\left(\bm{x}-t\bm{v},\bm{v} \right) \right|\leq \sqrt{\left|X(0)-(\bm{x}-t\bm{v}) \right|^{2}+\left|V(0)-\bm{v} \right|^{2} }\leq C\delta\sqrt{1+\delta^2}
			%		\end{align}
		%	combining \eqref{3.15}-\eqref{3.17} we have
		%		\begin{align}\label{3.18}
			%			\left|\left(X(0),V(0) \right)  \right|\geq\frac{1}{\sqrt{2}(\delta+1)}\left|\left(\bm{x},\bm{v} \right)  \right|-C\delta\sqrt{1+\delta^2}.
			%		\end{align}
		%	
		When $\delta\leq t_3\ll1$, we have
		\[|\bm x|+|\bm v|\leq  2(|X(0)|+|V(0)|)+1.\]	
		Hence we obtain
		\begin{align*}
			\lim\limits_{r\to\infty}\sup_{\tilde f\in \mathcal{S}}\sup_{|\bm x|+|\bm v|\geq r} \mathcal{T}(\tilde f)=&
			\lim\limits_{r\to\infty}\sup_{\tilde f\in \mathcal{S}}\sup_{|\bm x|+|\bm v|\geq r}f_0(X(0), V(0))\\
			\leq &\lim\limits_{r\to\infty}\sup_{\tilde f\in \mathcal{S}}\,\,\sup_{|X(0)|+|V(0)|\geq \frac r2-1 }f_0(X(0), V(0))=0,
		\end{align*}
		where we have used the fact $f_0\in L^1(\R^3\times\R^3)$ to get the last equality. We then apply the Arzel\`a--Ascoli theorem on bounded regions, and use uniform decay at infinity to obtain convergence on the whole space.  In this way we obtain the relative compactness of $ \mathcal{T} \mathcal{S}.$
		{\bf Step 4. Continuity of $ \mathcal{T}$.}  Let 
		\begin{align*}
			 \mathcal{T}\tilde{f}=f, \quad  \mathcal{T}\tilde{h}=h,
		\end{align*}
		and denote the
		corresponding characteristic flows by
		\begin{align*}
			\begin{cases}
				\dot{X}_{\tilde{f}}(s;t,\bm{x},\bm{v})=V_{\tilde{f}}(s;t,\bm{x},\bm{v})& \quad X_{\tilde{f}}(t;t,\bm{x},\bm{v})=\bm{x},\\
				\dot{V}_{\tilde{f}}(s;t,\bm{x},\bm{v})=\bm{E}_{\tilde{f}}(s,X_{\tilde{f}}(s))& \quad V_{\tilde{f}}(t;t,\bm{x},\bm{v})=\bm{v},
			\end{cases}
		\end{align*}
		and
		\begin{align*}
			\begin{cases}
				\dot{X}_{\tilde{h}}(s;t,\bm{x},\bm{v})=V_{\tilde{h}}(s;t,\bm{x},\bm{v})& \quad X_{\tilde{h}}(t;t,\bm{x},\bm{v})=\bm{x},\\
				\dot{V}_{\tilde{h}}(s;t,\bm{x},\bm{v})=\bm{E}_{\tilde{h}}(s,X_{\tilde{h}}(s))& \quad V_{\tilde{h}}(t;t,\bm{x},\bm{v})=\bm{v}.
			\end{cases}
		\end{align*}
		To show the continuity of $ \mathcal{T}$, we estimate the difference
		\begin{align}\label{3.19}
			\begin{split}
				| \mathcal{T}(\tilde f)- \mathcal{T}(\tilde h)|&=\left| f_{0}\left(X_{\tilde{f}}(0),V_{\tilde{f}}(0) \right) -f_{0}\left(X_{\tilde{h}}(0),V_{\tilde{h}}(0) \right)\right|\\
				&\leq \left\|f_{0} \right\|_{C^1}\left(\left|X_{\tilde{f}}(0)-X_{\tilde{h}}(0) \right| +\left|V_{\tilde{f}}(0)-V_{\tilde{h}}(0) \right|  \right) ,  	
			\end{split}
		\end{align}
		Integrating the  two characteristic systems and taking differences yield
		\begin{align}\label{xv-diff}
			\begin{split}
				&\left|X_{\tilde{f}}(0)-X_{\tilde{h}}(0) \right| +\left|V_{\tilde{f}}(0)-V_{\tilde{h}}(0) \right|\\\leq&\int_{0}^{t}\left|V_{\tilde{f}}(s)-V_{\tilde{h}}(s) \right|ds+\int_{0}^{t}\left|\bm{E}_{\tilde{f}}\left( s,X_{\tilde{f}}(s)\right) -\bm{E}_{\tilde{h}}\left( s,X_{\tilde{h}}(s)\right)  \right| ds.
			\end{split}
		\end{align}
		For the difference between the electric fields, we obtain 
		\begin{align}\label{electricty-1}
			\begin{split}
				&\left|\bm{E}_{\tilde{f}}\left( s,X_{\tilde{f}}(s)\right) -\bm{E}_{\tilde{h}}\left( s,X_{\tilde{h}}(s)\right)  \right|\\
				\leq&\left|\bm{E}_{\tilde{f}}\left( s,X_{\tilde{f}}(s)\right) -\bm{E}_{\tilde{h}}\left( s,X_{\tilde{f}}(s)\right)  \right|+\left|\bm{E}_{\tilde{h}}\left( s,X_{\tilde{f}}(s)\right) -\bm{E}_{\tilde{h}}\left( s,X_{\tilde{h}}(s)\right)  \right|\\
				\leq&\left|\bm{E}_{\tilde{f}}\left( s,X_{\tilde{f}}(s)\right) -\bm{E}_{\tilde{h}}\left( s,X_{\tilde{f}}(s)\right)  \right|+\left| \partial_{\bm x}\bm{E}_{\tilde{h}}\right| \left|X_{\tilde{f}}(s)-X_{\tilde{h}}(s) \right|.
			\end{split}
		\end{align}
		By the decomposition of $\bm{E}$, we further have
		\begin{align}\label{3.22}
			\begin{split}
				&\left|\bm{E}_{\tilde{f}}\left( s,X_{\tilde{f}}(s)\right) -\bm{E}_{\tilde{h}}\left( s,X_{\tilde{f}}(s)\right)  \right|\\
				\leq&\left|\overline{\bm{E}}_{\tilde{f}}\left( s,X_{\tilde{f}}(s)\right) -\overline{\bm{E}}_{\tilde{h}}\left( s,X_{\tilde{f}}(s)\right)  \right|+\left|\widehat{\bm{E}}_{\tilde{f}}\left( s,X_{\tilde{f}}(s)\right) -\widehat{\bm{E}}_{\tilde{h}}\left( s,X_{\tilde{f}}(s)\right)  \right|\\
				\leq &C\left\|\rho_{\tilde{f}}-\rho_{\tilde{h}} \right\|_{L^1}^{\frac{1}{3}} \left\|\rho_{\tilde{f}}-\rho_{\tilde{h}} \right\|_{L^\infty}^{\frac{2}{3}}+
				\left|\widehat{\bm{E}}_{\tilde{f}}\left( s,X_{\tilde{f}}(s)\right) -\widehat{\bm{E}}_{\tilde{h}}\left( s,X_{\tilde{f}}(s)\right)  \right|,
			\end{split}
		\end{align}
		where we use Lemma~\ref{lemma2.1} to derive the last inequality. So
		we need to bound the difference of $\widehat {\bm E}.$  So we study the nonlinear part of the Poisson equation:
		%Subtracting the equations for the nonlinear potentials gives
		\begin{align*}
			\Delta\left( \widehat{U}_{\tilde{f}}-\widehat{U}_{\tilde{h}}\right)=F\left(\bm{x}, U_{\tilde{f}}\right) -F\left(\bm{x}, U_{\tilde{h}}\right),\quad \widehat{U}_{\tilde{f}}-\widehat{U}_{\tilde{h}}=0 \text{ as }|\bm x|\to 0,
		\end{align*}
		which can be rewritten as
		\begin{align*}
			\Delta\hat w-d(t,\bm{x})\hat w=d(t,\bm{x})\left( \overline{{U}}_{\tilde{f}}-\overline{{U}}_{\tilde{h}}\right) , \quad \hat w=0 \text{ as }|\bm x|\to 0,
		\end{align*}
		with
		\begin{align*}
			\hat w=\widehat{U}_{\tilde{f}}-\widehat{U}_{\tilde{h}}, \quad d(t, \bm{x})=\int_{0}^{1}\partial_{s}F\left(\bm{x},U_{\tilde{h}}+\theta\left(U_{\tilde{f}}-U_{\tilde{h}} \right)  \right)d\theta \geq 0.
		\end{align*}
		The uniform bounds for the solutions from Proposition~\ref{lemma2.2} and \eqref{1.10} imply 
		\begin{align*}
			0\leq d(t,\bm{x})\leq C_*(\|U_{\tilde f}\|_{L^\infty(\R^3)}+\|U_{\tilde h}\|_{L^\infty(\R^3)})\leq C(L_0).
		\end{align*}
		For any $R>0$, the interior gradient estimate of the Poisson equation yields
		\begin{align*}
			|\nabla \hat w(\bm x)|\leq C(L_0)\left(R^{-1}\left\|\hat w \right\|_{L^{\infty}(B_R(\bm x))}+R\left\| \overline{{U}}_{\tilde{f}}-\overline{{U}}_{\tilde{h}} \right\|_{L^{\infty}(B_R(\bm x))} \right).
		\end{align*}
		Hence
		\begin{align}\label{nabla-hatw}
			\|\nabla\hat w\|_{L^\infty(\R^3)}\leq C( L_0)\left(R^{-1}\left\|\hat w \right\|_{L^{\infty}(\R^3)}+R\left\| \overline{{U}}_{\tilde{f}}-\overline{{U}}_{\tilde{h}} \right\|_{L^{\infty}(\R^3)} \right)
		\end{align}
		Then we take $R=1$ and then control $\|\hat w\|_{L^\infty}$. Indeed, we have
		\begin{equation}\label{hatw-bound}
			\|\hat w\|_{L^\infty(\R^3)}\leq C(L_0)\| \overline{{U}}_{\tilde{f}}-\overline{{U}}_{\tilde{h}}\|_{L^\infty(\R^3)}.
		\end{equation}
		If \eqref{hatw-bound} does not hold, we consider the set 
		$$\Omega_\sigma:=\{\bm x: \hat w-\| \overline{{U}}_{\tilde{f}}-\overline{{U}}_{\tilde{h}}\|_{L^\infty(\R^3)}>\sigma>0\}$$
		or  
		\[\Omega_{-\sigma}:=\{\bm x: \hat w+\| \overline{{U}}_{\tilde{f}}-\overline{{U}}_{\tilde{h}}\|_{L^\infty(\R^3)}<-\sigma<0\}\]
		We consider the set $\Omega_\sigma$ only, since the other set is treated similarly. In $\Omega_\sigma,$
		\[{{U}}_{\tilde{f}}-{{U}}_{\tilde{h}}\geq \hat w-\| \overline{{U}}_{\tilde{f}}-\overline{{U}}_{\tilde{h}}\|_{L^\infty(\R^3)}>\sigma>0\]
		Then
		\[F(\bm x, {{U}}_{\tilde{f}})> F(\bm x, {{U}}_{\tilde{h}}), \text{ i.e. }\Delta\hat w\geq0.\]
		Maximum principle for the Poisson equation gives
		\[\hat w\leq \hat w|_{\partial\Omega_\sigma}=\| \overline{{U}}_{\tilde{f}}-\overline{{U}}_{\tilde{h}}\|_{L^\infty(\R^3)}+\sigma,\]
		This is a contradiction. Thus \eqref{hatw-bound} holds. Inserting \eqref{hatw-bound} into \eqref{nabla-hatw} we get
		\begin{equation}\label{nabla-hatw-bound}
			\|\nabla\hat w\|_{L^\infty(\R^3)}\leq C( L_0)\left\| \overline{{U}}_{\tilde{f}}-\overline{{U}}_{\tilde{h}} \right\|_{L^{\infty}(\R^3)}
			\leq C( L_0)\left\|\rho_{\tilde{f}}-\rho_{\tilde{h}} \right\|_{L^\infty}^{\frac{1}{3}}\left\|\rho_{\tilde{f}}-\rho_{\tilde{h}} \right\|_{L^1}^{\frac{2}{3}}.
		\end{equation}
		Substituting \eqref{nabla-hatw-bound} into \eqref{3.22}, using \eqref{electricty-1} and \eqref{e-bound}, we obtain
		\begin{equation}\label{electricity-2}
			\begin{split}
				|\widehat{\bm{E}}_{\tilde{f}}\left( s,X_{\tilde{f}}(s)\right) -\widehat{\bm{E}}_{\tilde{h}}\left( s,X_{\tilde{h}}(s)\right)|\leq& C( L_0)\left\|\rho_{\tilde{f}}-\rho_{\tilde{h}} \right\|_{L^\infty}^{\frac{1}{3}}\left\|\rho_{\tilde{f}}-\rho_{\tilde{h}} \right\|_{L^1}^{\frac{2}{3}}\\
				&\quad +C( L_0)\left|X_{\tilde{f}}(s)-X_{\tilde{h}}(s) \right|.
			\end{split}
		\end{equation}
		Inserting \eqref{electricity-2} into \eqref{xv-diff}, we obtain
		\begin{align}\label{3.27}
			\begin{split}
				&\left|X_{\tilde{f}}(0)-X_{\tilde{h}}(0) \right| +\left|V_{\tilde{f}}(0)-V_{\tilde{h}}(0) \right|\\
				\leq&C( L_0)\int_{0}^{t}\left|V_{\tilde{f}}(s)-V_{\tilde{h}}(s) \right|+\left|X_{\tilde{f}}(s)-X_{\tilde{h}}(s) \right|ds\\
				&\quad +C( L_0)\int_{0}^{t}\left\|\rho_{\tilde{f}}-\rho_{\tilde{h}} \right\|_{L^\infty}^{\frac{1}{3}} \left\|\rho_{\tilde{f}}-\rho_{\tilde{h}} \right\|_{L^1}^{\frac{2}{3}}ds.
			\end{split}
		\end{align}
		Gronwall's inequality implies
		\begin{align}\label{xv-diff-bound}
			\left|X_{\tilde{f}}(0)-X_{\tilde{h}}(0) \right| +\left|V_{\tilde{f}}(0)-V_{\tilde{h}}(0) \right|\leq e^{C( L_0)t}\int_{0}^{t}\left\|\rho_{\tilde{f}}-\rho_{\tilde{h}} \right\|_{L^\infty}^{\frac{1}{3}} \left\|\rho_{\tilde{f}}-\rho_{\tilde{h}} \right\|_{L^1}^{\frac{2}{3}}ds\,.
		\end{align}
		Choose $0<\iota<\frac{\gamma-3}{\gamma}$, then
		\begin{align*}
			\begin{split}
				\left|\rho_{\tilde{f}}-\rho_{\tilde{h}} \right| &\leq \int_{\R^3}\left|\tilde{f}-\tilde{h} \right|d\bm{v}\leq \left\| \tilde{f}-\tilde{h}\right\|^{\iota}_{L^\infty} \int_{\R^3}\left|\tilde{f}-\tilde{h} \right|^{1-\iota}d\bm{v}\\&\leq \left\| \tilde{f}-\tilde{h}\right\|^{\iota}_{L^\infty}\int_{\R^3}\frac{C}{\left(1+\left|\bm{v}-\frac{\bm{x}}{t+\alpha} \right|  \right)^{(1-\iota)\gamma} }d\bm{v}\leq C\left\| \tilde{f}-\tilde{h}\right\|^{\iota}_{L^\infty}.
			\end{split}
		\end{align*}
		Combining this with \eqref{3.19}, \eqref{xv-diff-bound}, $L^1$ uniform bound and the above bound,  we have
		\begin{align*}
			\left| \mathcal{T}(\tilde f)- \mathcal{T}(\tilde h) \right|\leq e^{C( L_0)t}Ct \sup_{t\in[0, \delta]}\left\| \tilde{f}-\tilde{h}\right\|^{\frac{\iota}{3}}_{L^\infty}\leq \sup_{t\in[0, \delta]}\left\| \tilde{f}-\tilde{h}\right\|^{\frac{\iota}{3}}_{L^\infty}
		\end{align*}
		for $t<\delta<\min\{t_1, t_2, t_3\}$ small enough.
		Thus $ \mathcal{T}$ is continuous. 
		
		Now we fix the constants $L$ large enough and $\delta$ small enough such that conditions on them  hold in the above argument. Then Schauder fixed-point theorem yields a fixed point $f$ of $ \mathcal{T}$ in $ \mathcal{S}$. 
		For such $f\in \mathcal{S}$, by \eqref{e-bound}, we  have the corresponding characteristics $X, V\in C^1([0,\delta]\times[0,\delta]\times\R^3\times\R^3)$, 
		which implies that $f\in C^1([0,\delta]\times\R^3\times\R^3).$  By the definition of $ \mathcal{T}$ and the regularity of $f$,  we can see that $f$ is a classical solution to the Cauchy problem \eqref{1.5}.
	\end{proof}

	\section{Global existence } \label{s-global} 
	Having established local existence, we establish {\it a priori} estimates of \eqref{1.5}.  As shown in Proposition~\ref{lemma2.2}, $L^{\frac53}$ bound of density $\rho$ must first be established; this estimate is closely related to the kinetic energy. However, the kinetic energy need not be finite, and our assumptions are formulated in velocity-shifted coordinates. Thus  we investigate moments in the velocity-shifted coordinate $\bm x-\bm v t$.  
	%For any $l>0$, define
	%	\begin{align*}
		%		H_{l}(t):=\int_{\R^3}\int_{{\R^3}}|\bm{x}-(t+\alpha)\bm{v}|^{l}f(t,\bm{x},\bm{v})d\bm{v}d\bm{x}.
		%	\end{align*}
	%Then we have
	\begin{lemma}\label{l-moment}
		Let $T>0$, and suppose that $f$ is a classical solution to the Cauchy problem \eqref{1.5} in $[0, T]\times\R^3\times\R^3$. Then for any integers $l, k>0$ 
		\begin{align}\label{4.1}
			\begin{split}
				&\left\| \int_{\R^3}|\bm{x}-(t+\alpha)\bm{v}|^{l}f(t,\bm{x},\bm{v})d\bm{v}\right\|_{\frac{3+k}{3+l}}\\&\leq C(t+\alpha)^{\frac{3(l-k)}{3+k}}\left( \int\int_{{\R^3}\times {\R^3}}|\bm{x}-(t+\alpha)\bm{v}|^{k}f(t,\bm{x},\bm{v})d\bm{v}d\bm{x}\right)^{\frac{3+l}{3+k}}.
			\end{split}
		\end{align}
	\end{lemma}
	\begin{proof}
		A direct calculation yields
		\begin{align*}
			\begin{split}
				\int_{\R^3}|\bm{x}-(t+\alpha)\bm{v}|^{l}f(t,\bm{x},\bm{v})d\bm{v}
				=&\int_{|\bm{x}-(t+\alpha)\bm{v}|\leq R}|\bm{x}-(t+\alpha)\bm{v}|^{l}f(t,\bm{x},\bm{v})d\bm{v}\\
				&\quad +\int_{|\bm{x}-(t+\alpha)\bm{v}|> R}|\bm{x}-(t+\alpha)\bm{v}|^{l}f(t,\bm{x},\bm{v})d\bm{v}\\
				\leq&\|f\|_{L^\infty(\R^3)}\int_{|\bm{x}-(t+\alpha)\bm{v}|\leq R}|\bm{x}-(t+\alpha)\bm{v}|^{l}d\bm{v}\\
				&\quad +R^{l-k}\int_{\R^3}|\bm{x}-(t+\alpha)\bm{v}|^{k}f(t,\bm{x},\bm{v})d\bm{v}\\
				\leq&C(t+\alpha)^{-3}R^{l+3}\|f\|_{L^\infty}\\
				&\quad +R^{l-k}\int_{\R^3}|\bm{x}-(t+\alpha)\bm{v}|^{k}f(t,\bm{x},\bm{v})d\bm{v}.
			\end{split}
		\end{align*}
		We choose
		\begin{align*}
			R=(t+\alpha)^{\frac{3}{k+3}}\|f\|^{-\frac{1}{3+k}}_{L^\infty(\R^3)}\left(\int_{\R^3}|\bm{x}-(t+\alpha)\bm{v}|^{k}f(t,\bm{x},\bm{v})d\bm{v} \right)^{\frac{1}{k+3}},
		\end{align*} then
		\begin{align*}
			\begin{split}
				&\int_{\R^3}|\bm{x}-(t+\alpha)\bm{v}|^{l}f(t,\bm{x},\bm{v})d\bm{v}\\&\leq C(t+\alpha)^{\frac{3(l-k)}{3+k}}\left( \int_{\R^3}|\bm{x}-(t+\alpha)\bm{v}|^{k}f(t,\bm{x},\bm{v})d\bm{v}\right)^{\frac{3+l}{3+k}}.
			\end{split}
		\end{align*}
		Taking the $L^{\frac{3+k}{3+l}}$ norm of both sides with respect to $\bm{x}$, we obtain \eqref{4.1}.
	\end{proof}
	
	In particular, 
	%	when $l=0$, we have
	%	\begin{align}\label{4.2}
		%		\|\rho\|_{\frac{k+3}{3}}\leq C(t+\alpha)^{-\frac{3k}{3+k}}\left( \int_{\R^3}\int_{ {\R^3}}|\bm{x}-(t+\alpha)\bm{v}|^{k}f(t,\bm{x},\bm{v})d\bm{v}d\bm{x}\right)^{\frac{3}{3+k}},
		%	\end{align}
	%	where $k\geq l$. 
	taking $l=0,\, k=2$ leads to 
	\begin{align}\label{rho-5-3}
		\|\rho\|_{\frac{5}{3}}\leq C(t+\alpha)^{-\frac{6}{5}}\left( \int_{\R^3}\int_{ {\R^3}}|\bm{x}-(t+\alpha)\bm{v}|^{2}f(t,\bm{x},\bm{v})d\bm{v}d\bm{x}\right)^{\frac{3}{5}},
	\end{align}
	Therefore, we study the evolution of the second moment of $f$ in the velocity-shifted coordinate and establish {\it a priori} estimates.  We first establish the bound of initial modified energy.
	\begin{lemma}
			Let  
			\begin{align}\label{ef0}
					e(f_{0}):=\frac{1}{2}\int_{\R^3}\int_{\R^3}\left|\bm{v}-\frac{\bm{x}}{\alpha} \right|^{2}f_{0}d\bm{v}d\bm{x}+\int_{\R^3}\int_0^{U_0}\!\!s\partial_sF(\bm{x},s)ds d\bm{x}+\frac{1}{2}\int_{\R^3}|\bm E_{0}|^{2}d\bm{x} 
				\end{align}
			for some $\alpha>0$, where $\bm E_0=-\nabla_{\bm x}U_0$ and $U_0$ is the solution to the nonlinear Poisson equation corresponding to $f_0.$  Assume all the conditions in Theorem \ref{main1.1} hold. Then there exists a constant $C$ depending on $L_0$ such that
	\begin{equation}\label{ef0-bound}
		e(f_0)\leq C.
	\end{equation}
	\end{lemma}
\begin{proof}
	 $f_0\in L^1(\R^3\times\R^3)$ implies $\rho(0, \bm x)\in L^1(\R^3).$ From \eqref{1.6} and $\gamma>3$, we also have that
	 \begin{equation}\label{rho-l-infinity}
	 	\rho(0, \bm x)=\int_{\R^3}f_0d\bm v\leq \int_{\R^3}\frac{L_0}{(1+\left|\bm v-\frac{\bm x}{\alpha}\right|)^{\gamma}}d\bm{v}\leq C(L_0).
	 \end{equation}
 Hence, we have $\rho(0, \bm x)\in L^{\frac53}(\R^3)$ by interpolation. Following the argument for Proposition \ref{lemma2.2}, we can get that $U_0$ is well-defined and 
\begin{equation}\label{e0-bound}
	\|U_0\|_{L^\infty(\R^3)}\leq C(L_0), \quad \|\bm E_0\|_{L^2(\R^3)}=\|\nabla U_0\|_{L^2(\R^3)}\leq C(L_0).
\end{equation}
Moreover,  by the proof of  Lemma \ref{l1-bound}, we can also have
\begin{equation}\label{fu0-bound}
	\|F(\bm x, U_0)\|_{L^1(\R^3)}+\|F(\bm x, U_0)\|_{L^\infty(\R^3)}\leq C(L_0).
\end{equation}
So we infer from $\partial_sF(\bm{x},s)\geq0$ that
\begin{align*}
	0\leq\int_0^{U_0}\!\!s\partial_sF(\bm{x},s)ds=&U_0F(\bm x, U_0)-\int_0^{U_0}F(\bm x, s)ds\\
	=&U_0(F(\bm x, U_0)-F(\bm x, 0))-\int_0^{U_0}(F(\bm x, s)-F(\bm x, 0))ds\\
	\leq&U_0(F(\bm x, U_0)-F(\bm x, 0))
\end{align*}
Hence, we can also get that
\begin{equation}\label{u0s-bound}
\int_{\R^3}\int_0^{U_0}\!\!s\partial_sF(\bm{x},s)dsd\bm{x}\leq \|U_0\|_{L^\infty(\R^3)}(\|F(\bm x, U_0)\|_{L^1(\R^3)}+\|F(\bm x, 0)\|_{L^1(\R^3)})\leq C(L_0).
\end{equation}
The estimates \eqref{e0-bound}, \eqref{u0s-bound}, \eqref{1.8} together with \eqref{ef0} imply \eqref{ef0-bound}.
\end{proof}
	Then we study the evolution of modified energy.
	\begin{lemma}\label{lemma4.1}
		Let $T>0$, and suppose that $f$ is a classical solution to the Cauchy problem \eqref{1.5} in $[0, T]\times\R^3\times\R^3$ with  $\|\rho\|_{L^{\frac53}(\R^3)}<\infty$. Then 
		\begin{align}\label{energy-evo}
			\begin{split}
				\frac{d}{dt}e(f)=&-\frac{1}{t+\alpha}\int_{\R^3}\int_{ {\R^3}}\left|\bm{v}-\frac{\bm{x}}{t+\alpha} \right|^{2}fd\bm{v}d\bm{x}-\frac{1}{2(t+\alpha)}\int_{\R^3}|\bm{E}|^2d\bm{x}\\
				&-\frac{1}{t+\alpha}\int_{{\R^3}} 3H(\bm{x},U)+\bm{x}\cdot\nabla_{\bm{x}}H(\bm{x},U(\bm x))d\bm{x}, 
			\end{split}
		\end{align}
		where $e(f)$ is defined in \eqref{e-f} and 
		$H(\bm{x},s)=\int_{0}^{s}F(\bm{x},r)dr$.
		%	We use $\nabla$ for the total spatial gradient of a composite
		%	function such as $H(\bm{x},U(\bm{x}))$, whereas $\nabla_{\bm{x}}$ denotes differentiation with respect to the first argument
		%	only.
	\end{lemma}
	\begin{proof}
		Differentiating the second moment, using the equation \eqref{1.5} we have
		\begin{align*}
			&\frac{d}{dt}\frac{1}{2}\int_{\R^3}\int_{\R^3}\left|\bm{v}-\frac{\bm{x}}{t+\alpha} \right|^{2}fd\bm{v}d\bm{x}\\
			=&\frac{1}{(t+\alpha)^2}\int_{\R^3}\int_{\R^3}\left(\bm{v}-\frac{\bm{x}}{t+\alpha} \right)\cdot\bm{x}fd\bm{v}d\bm{x}\\
			&-\frac{1}{2}\int_{\R^3}\int_{\R^3}\left|\bm{v}-\frac{\bm{x}}{t+\alpha} \right|^{2}\left(\bm{v}\cdot\nabla_{\bm{x}}f+\bm{E}\cdot\nabla_{\bm{v}}f \right)d\bm{v}d\bm{x}.
		\end{align*}
		For the second term on the right-hand side of the above equality, we use integration by parts to get 
		\begin{align*}
			\frac12\int_{\R^3}\int_{\R^3}\left|\bm{v}-\frac{\bm{x}}{t+\alpha} \right|^{2}\bm{v}\cdot\nabla_{\bm{x}}f\,d\bm{v}d\bm{x}=&\int_{\R^3}\int_{\R^3} \frac{f}{t+\alpha}\bm v\cdot\left(\bm v-\frac{\bm x}{t+\alpha}\right)d\bm{v}d\bm{x}\\
			\frac12\int_{\R^3}\int_{\R^3}\left|\bm{v}-\frac{\bm{x}}{t+\alpha} \right|^{2}\bm E\cdot\nabla_{\bm v}f d\bm v d\bm v=&\int_{\R^3}\int_{\R^3} f\bm E\cdot\left(\bm v-\frac{\bm x}{t+\alpha}\right)d\bm x d\bm v
		\end{align*}
		Thus we have
		\begin{align}\label{de-1}
			\begin{split}
				&\frac{d}{dt}\frac{1}{2}\int_{\R^3}\int_{\R^3}\left|\bm{v}-\frac{\bm{x}}{t+\alpha} \right|^{2}fd\bm{v}d\bm{x}
				=-\frac{1}{(t+\alpha)}\int_{\R^3}\int_{\R^3}\left|\bm{v}-\frac{\bm{x}}{t+\alpha} \right|^{2}fd\bm{v}d\bm{x}\\
				&\qquad \qquad +\int_{\R^3}\bm{E}\cdot\int_{\R^3}f\bm v d\bm v d\bm{x}-\frac{1}{t+\alpha}\int_{\R^3}\bm{x}\cdot\bm E\rho d\bm x.
			\end{split}
		\end{align}
		Observe that
		\[\rho=-\Delta U+F(\bm x, U),\,\quad \bm E=-\nabla U.\]
		We can rewrite the last term in \eqref{de-1} as
		\begin{align}
			&-\frac{1}{(t+\alpha)}\int_{{\R^3}}\bm x\cdot\bm{E}\rho d\bm{x}=\frac{1}{t+\alpha}\int_{\R^3}\bm{x}\cdot\nabla U(F(\bm{x},U)-\Delta U) d\bm{x}
			\notag\\
			=&\frac{1}{t+\alpha}\int_{\R^3}\bm{x}\cdot \nabla [H(\bm{x},U)]d\bm{x}-\frac{1}{t+\alpha}\int_{{\R^3}}\bm{x}\cdot\nabla_{\bm{x}}H(\bm{x},U)d\bm{x}\notag\\
			&-\frac{1}{(t+\alpha)}\int_{\R^3}\left( \bm{x}\cdot \nabla U\right) \Delta Ud\bm{x}.\label{inte}
		\end{align}
		We claim the following identities
		
		{\bf Claim:} 
		\begin{align}
			\int_{\R^3}\bm{x}\cdot \nabla [H(\bm{x},U)]d\bm{x}=&-\int_{\R^3}3H(\bm x, U)d\bm x,\label{h-int}\\
			\int_{\R^3}\bm x\cdot\nabla U\Delta Ud\bm x=&\frac12\int_{\R^3}|\bm E|^2d\bm x.\label{uint}
		\end{align}
		We prove the claim below. Inserting \eqref{inte}--\eqref{uint} into \eqref{de-1}, we have
		\begin{align}\label{de-2}
			\begin{split}
				&\frac{d}{dt}\frac{1}{2}\int_{\R^3}\int_{\R^3}\left|\bm{v}-\frac{\bm{x}}{t+\alpha} \right|^{2}fd\bm{v}d\bm{x}
				=-\frac{1}{(t+\alpha)}\int_{\R^3}\int_{\R^3}\left|\bm{v}-\frac{\bm{x}}{t+\alpha} \right|^{2}fd\bm{v}d\bm{x}\\
				&\qquad +\int_{\R^3}\bm{E}\cdot\int_{\R^3}f\bm v d\bm v d\bm{x}-\frac{1}{t+\alpha}\int_{\R^3}\left(3H(\bm x, U)+\bm x\cdot\nabla_{\bm x}H(\bm x, U)+\frac12|\bm E|^2\right) d\bm x
			\end{split}
		\end{align}
		
		For the electric-field energy, we obtain
		\begin{align*}
			\frac{d}{dt}\frac{1}{2}\int_{\R^3}|\bm E|^{2}d\bm{x}=&\int_{\R^3}\bm{E}\cdot\bm{E}_{t}d\bm{x}=-\int_{\R^3}\nabla U\cdot\bm{E}_{t}d\bm{x}=\int_{\R^3}U\partial_{t}(\nabla\cdot \bm E)d\bm{x}\\
			=&-\int_{\R^3}U\partial_{t}(\Delta U)d\bm{x}=-\int_{\R^3}U\partial_{t}(F(\bm{x},U)-\rho)d\bm{x}\\
			=&-\int_{\R^3}U\partial_{s}F(\bm{x},U)U_{t}d\bm{x}+\int_{\R^3}U\rho_{t}d\bm{x}.
		\end{align*}
		Note that
		\[\int_{\R^3}U\rho_{t}d\bm{x}=-\int_{\R^3}U\nabla\cdot\int_{\R^3}f\bm vd\bm v d\bm x=-\int_{\R^3}\bm E\cdot\int_{\R^3}f\bm vd\bm v d\bm x.\]
		So we have
		\begin{align}\label{de-3}
			\frac{1}{2}\frac{d}{dt}\int_{\R^3}|\bm{E}|^{2}d\bm{x}=-\int_{\R^3}U\partial_{s}F(\bm{x},U)U_{t}d\bm{x}-\int_{\R^3}\bm{E}\cdot\int_{\R^3}f\bm vd\bm v d\bm x.
		\end{align}
		The evolution of the nonlinear potential energy is given by
		\begin{align}\label{de-4}
			\frac{d}{dt}\int_{\R^3}\int_{0}^{U}s\partial_{s}F(\bm{x},s)dsd\bm{x}=\int_{\R^3}U\partial_{s}F(\bm{x},U)U_{t}d\bm{x}.
		\end{align}
	Recalling 
	\begin{align*}
		e(f):=\frac{1}{2}\int_{\R^3}\int_{\R^3}\left|\bm{v}-\frac{\bm{x}}{t+\alpha} \right|^{2}fd\bm{v}d\bm{x}+\int_{\R^3}\int_0^Us\partial_sF(\bm x, s)d\bm{x}+\frac{1}{2}\int_{\R^3}|\bm E|^{2}d\bm{x}. 
	\end{align*}
		summing up \eqref{de-2}--\eqref{de-4}, we finally obtain the conclusion \eqref{energy-evo}.
		
		Now we prove the claim. 
		
		{\bf Proof of \eqref{h-int}:} Choose the smooth cutoff function $\chi_{R}$  as before such that it takes 1 when $|\bm x|\leq R$, vanishes when $|\bm x|\geq 2R$  and $|\nabla\chi_R|\leq \frac CR$ for some constant $R$ and $C$. We 
		have
		\begin{align*}
			\int_{\R^3}\bm{x}\cdot \nabla H(\bm{x},U) d\bm{x}=\lim_{R\to \infty}\int_{\R^3}\bm{x}\cdot \nabla H(\bm{x},U)\chi_{R} d\bm{x}
		\end{align*}
		So we calculate by integration by parts
		\begin{align*}
			\int_{\R^3}\bm{x}\cdot \nabla [H(\bm{x},U)]\chi_{R} d\bm{x}=-3\int_{{\R^3}}H(\bm{x},U)\chi_{R} d\bm{x}-\int_{R\leq|\bm{x}|\leq 2R}\bm{x}\cdot\nabla\chi_{R} H(\bm{x},U)d\bm{x},
		\end{align*}
		where 
		\[\lim\limits_{R\rightarrow+\infty}\int_{R\leq|\bm{x}|\leq 2R}\left| \bm{x}\cdot\nabla\chi_{R} H(\bm{x},U)\right| d\bm{x}\leq C\lim\limits_{R\rightarrow+\infty}\int_{R\leq|\bm{x}|\leq 2R} \left| H(\bm{x},U)\right|d\bm{x}\,.\] 
		So we shall control $\|H(\bm x, U)\|_{L^1(\R^3)}$. By the definition of $H(\bm{x},s)$, we have
		\begin{align}\label{4.4}
			H(\bm{x},U)=\int_{0}^{U}F(\bm{x},s)ds=\int_0^U\Big( F(\bm x, s)-F(\bm x, 0)\Big)ds+UF(\bm{x},0),
		\end{align}
		Since $F(\bm x, s)$ is increasing with respect to $s$, we have
		\begin{align*}
			0\leq \int_0^U\Big( F(\bm x, s)-F(\bm x, 0)\Big)ds\leq U(F(\bm x, U)-F(\bm x, 0))\,.
		\end{align*}
		From Proposition~\ref{lemma2.2} and Lemma~\ref{l1-bound}, we have
		\begin{align*}
			\|U(F(\bm x, U)-F(\bm x, 0))\|_{L^1(\R^3)}\leq \|U\|_{L^\infty(\R^3)}(\|F(\bm x, U)\|_{L^1(\R^3)}+F(\bm x, 0\|_{L^1(\R^3)}))<\infty,
		\end{align*}
		and then we have $\|H(\bm x, U)\|_{L^1(\R^3)}<\infty$, which implies
		\[\lim\limits_{R\rightarrow+\infty}\int_{R\leq|\bm{x}|\leq 2R} \left| H(\bm{x},U)\right|d\bm{x}=0.\]
		So \eqref{h-int} is achieved.
		
		{\bf Proof of \eqref{uint}:}  Same as the above argument, integrating by parts gives
		\begin{align*}
			\begin{split}
				&\int_{\R^3}\left( \bm{x}\cdot \nabla U\right) \Delta U\chi_{R} d\bm{x}\\
				=& \frac{1}{2}\int_{\R^3}|\bm{E}|^{2}\chi_{R} d\bm{x}+\frac{1}{2}\int_{{\R^3}}\bm{x}\cdot\nabla\chi_{R}\left(\nabla U\cdot\nabla U \right)d\bm{x}-\int_{{\R^3}}\left( \bm{x}\cdot\nabla U\right)\nabla U\cdot \nabla\chi_{R}d\bm{x}.
			\end{split}
		\end{align*}
		The first cutoff error is estimated as follows:
		\begin{align*}
			\left|\int_{{\R^3}}\bm{x}\cdot\nabla\chi_{R}\left(\nabla U\cdot\nabla U \right)d\bm{x} \right| \leq \int_{R\leq |\bm{x} |\leq 2R}|\bm{x}||\nabla\chi_{R}|\left|\nabla U \right|^{2}d\bm{x}\leq C\int_{R\leq |\bm{x} |\leq 2R}\left|\nabla U \right|^2d\bm{x} ,
		\end{align*}
		which vanishes as $R\rightarrow\infty$ because $\bm{E}\in L^2$ by Proposition~\ref{lemma2.2}. Similarly,
		\begin{align*}
			\lim_{R\rightarrow\infty}\left|\int_{{\R^3}}\bm{x}\cdot\nabla\chi_{R}\left(\nabla U\cdot\nabla U \right)d\bm{x} \right| \leq\lim_{R\rightarrow\infty}C\int_{R\leq |\bm{x} |\leq 2R}\left|\nabla U \right|^2d\bm{x} =0,
		\end{align*}
		and
		\begin{align*}
			\lim_{R\rightarrow\infty}\left|\int_{{\R^3}}\left( \bm{x}\cdot\nabla U\right)\nabla U\cdot \nabla\chi_{R} d\bm{x} \right| =0.
		\end{align*}
		Therefore,
		\begin{align*}
			\lim_{R\rightarrow\infty}\left(\int_{\R^3}\left( \bm{x}\cdot \nabla U\right) \Delta U\chi_{R} d\bm{x} \right) =	\lim_{R\rightarrow\infty}\left( \frac{1}{2}\int_{\R^3}|\bm{E}|^{2}\chi_{R} d\bm{x}\right),
		\end{align*}
		which implies \eqref{uint}.
	\end{proof}
	We next derive the bound of modified energy and a sharper estimate for $\|\rho\|_{L^{\frac53}(\R^3)}<\infty\,.$
	\begin{lemma}\label{lemma4.2}
		Let $T>0$, and suppose that $f$ is a classical solution to the Cauchy problem \eqref{1.5} in $[0, T]\times\R^3\times\R^3$ with  $\|\rho\|_{L^{\frac53}(\R^3)}<\infty\,.$ Then
		\begin{align*}
			 \int_{{\R^3}\times{\R^3}}\left|\bm{v}-\frac{\bm{x}}{t+\alpha} \right|^{2}fd\bm{v}d\bm{x}\leq C(T)\,,\quad \left\|\rho \right\|_{L^\frac{5}{3}(\R^3)}\leq C(T)\,.
		\end{align*}
	\end{lemma}
	\begin{proof}
		Recall that 
		\begin{align*}
			&H(\bm x, s)=\int_0^sF(\bm x, r)dr,\\
			&\Psi(\bm x, s)=\int_0^s(F(\bm x, r)-F(\bm x, 0))dr.
		\end{align*}
	 It is easy to get
		\begin{align*}
			H(\bm x, U)=&\Psi(\bm x, U)+UF(\bm x, 0),\\
			\nabla_{\bm{x}}H(\bm{x},s)=&\nabla_{\bm x}\Psi(\bm x, U)+s\nabla_{\bm x}F(\bm x, 0)\,,
		\end{align*}
	and then
	\begin{align*}
		&\int_{\R^3}\Big(3H(\bm x, U)+\bm x\cdot\nabla_{\bm x}H(\bm x, U)\Big)d\bm x\\
		=&\int_{\R^3}\Big(3\Psi(\bm x, U)+\bm x\cdot\nabla_{\bm x}\Psi(\bm x, U)\Big)d\bm x
		+\int_{\R^3}U\nabla\cdot(\bm x F(\bm x, 0)))d\bm x\\
		=&\int_{\R^3}\Big(3\Psi(\bm x, U)+\bm x\cdot\nabla_{\bm x}\Psi(\bm x, U)\Big)d\bm x
		-\int_{\R^3}F(\bm x, 0)\bm x\cdot \nabla U d\bm x,
	\end{align*}
where in the last equality we used integration by parts, which can be verified as the proof for \eqref{h-int}.
	Using \eqref{1.16} and \eqref{1.15}, we have
		\begin{align}\label{4.7}
			\begin{split}
			\left|	\int_{{\R^3}}3H(\bm x, U)+\bm x\cdot\nabla_{\bm x}H(\bm x, U) d\bm{x}\right|
				&\leq CM\|\nabla U\|_{L^2} +(M+3)\left\|\Psi(\bm{x},U) \right\| _{L^1(\R^3)} 
				%\\&\leq C\left(1+\left\|\rho \right\|^{\frac{5}{12}}_{\frac{5}{3}} +M\left\|\rho \right\|^{\frac{5}{6}}_{\frac{5}{3}}  \right), 
			\end{split}
		\end{align}
		Hence we shall show the $L^1$ bound of $\Psi(\bm{x},U).$ Note that by the monotonicity of $F(\bm x, s)$ with respect to $s$, 
		\begin{align*}
			0\leq \Psi(\bm x, U)=\int_0^U(F(\bm x, s)-F(\bm x, 0))ds\leq U(F(\bm x, U)-F(\bm x, 0))=:U\beta(\bm x, U).
		\end{align*}
	By \eqref{L1-Ubeta} we have
		\begin{align*}
			\int_{\R^3}\beta(\bm x, U)Ud\bm x
			\leq\|U\|_{L^6(\R^3)}\|F(\bm x, 0)-\rho\|_{L^{\frac65}(\R^3)}.
		\end{align*}
		Since
		\[\|F(\bm x, 0)-\rho\|_{L^{\frac65}(\R^3)}\leq \|F(\bm x, 0)-\rho\|_{L^{1}(\R^3)}^{\frac7{12}}\|F(\bm x, 0)-\rho\|_{L^{\frac53}(\R^3)}^{\frac5{12}},\]
		using Proposition~\ref{lemma2.2} on the bound of $\|U\|_{L^6(\R^3)}$, we further have
		\begin{equation*}
			\int_{\R^3}\beta(\bm x, U)Ud\bm x\leq C \|F(\bm x, 0)-\rho\|^{\frac{7}{6}}_{L^{1}(\R^3)}\|F(\bm x, 0)-\rho\|^{\frac{5}{6}}_{L^{\frac53}(\R^3)}\,.
		\end{equation*}
	     Note that $\|\rho\|_{L^1(\R^3)}=\|\rho(0, \bm x)\|_{L^1(\R^3)}\leq M$.
		Combining with $L^p$ bounds of $F(\bm x, 0)$, we  get
		\begin{equation}\label{psi-l1}
			\left\|\Psi(\bm{x},U) \right\| _{L^1(\R^3)} \leq\int_{\R^3}\beta(\bm x, U)Ud\bm x\leq C\left(1+\|\rho\|_{L^{\frac53}(\R^3)}\right)
		\end{equation}
		Inserting \eqref{psi-l1} into \eqref{4.7}, using Proposition \ref{lemma2.2}, we have
		\begin{align*}
			\left|	\int_{{\R^3}}3H(\bm x, U)+\bm x\cdot\nabla_{\bm x}H(\bm x, U) d\bm{x}\right|\leq CM\left(1+\|\rho\|_{L^{\frac53}(\R^3)}\right)
		\end{align*}
		Therefore,  integration of \eqref{energy-evo} over $[0, T]$  implies
		\begin{align*}
			e(f)\leq& e(f_0)+\int_0^T-\frac{1}{t+\alpha}\int_{\R^3}\Big(3H(\bm x, U)d\bm x+\bm x\cdot\nabla_{\bm x}H(\bm x, U(\bm x))d\bm x dt \notag\\
			\leq& e(f_0)+\int_0^T\frac{C}{t+\alpha}\Big(1+\|\rho\|_{L^{\frac53}(\R^3)}\Big)dt\,. 
		\end{align*}
		Recall 
		\begin{align*}
			e(f):=&\frac{1}{2}\int_{\R^3}\int_{\R^3}\left|\bm{v}-\frac{\bm{x}}{t+\alpha} \right|^{2}fd\bm{v}d\bm{x}+\int_{\R^3}\int_{0}^{U}s\partial_{s}F(\bm{x},s)dsd\bm{x}+\frac{1}{2}\int_{\R^3}|E|^{2}d\bm{x}\\
			\geq&\frac{1}{2}\int_{\R^3}\int_{\R^3}\left|\bm{v}-\frac{\bm{x}}{t+\alpha} \right|^{2}fd\bm{v}d\bm{x},
		\end{align*}
		and then by \eqref{ef0-bound}, we arrive at that
		\begin{equation}\label{energy-bound}
			\int_{\R^3}\int_{\R^3}\left|\bm{v}-\frac{\bm{x}}{t+\alpha} \right|^{2}fd\bm{v}d\bm{x}\leq C+C\int_0^T\Big(1+\|\rho\|_{L^{\frac53}(\R^3)}\Big)dt\,.
		\end{equation}
		Now set $$\left\|\rho \right\|_{L^\frac{5}{3}(\R^3)}(t)=A(t).$$
		With \eqref{rho-5-3} 
		we have
		\begin{align*}
			A(T)\leq& C(t+\alpha)^{-\frac{6}{5}}\left( \int_{\R^3}\int_{\R^3}|\bm{x}-(t+\alpha)\bm{v}|^{2}f(t,\bm{x},\bm{v})d\bm{v}d\bm{x}\right)^{\frac{3}{5}}\\
			=&C\left( \int_{\R^3}\int_{\R^3}\left|\bm{v}-\frac{\bm{x}}{t+\alpha}\right|^{2}f(t,\bm{x},\bm{v})d\bm{v}d\bm{x}\right)^{\frac{3}{5}}\\
			\leq& C(T)+\left(C\int_0^T A(t)dt\right)^{\frac35}
		\end{align*}
		Thus
		\begin{align*}
			A^{\frac{5}{3}}(T)\leq C\int_{0}^{T} A(t)dt+C(T)\,,
		\end{align*}
		Applying Gronwall's inequality gives a uniform bound for $\|\rho\|_{L^{\frac53}(\R^3)}.$  Substituting this bound into \eqref{energy-bound}, we get the second conclusion on the velocity-shifted moment.
	\end{proof}
	
	We next apply Pfaffelmoser's Lagrangian approach to estimate the electric field.
	\begin{lemma}\label{electricity-l1}
		Let $T>0$, and suppose that $f$ is a classical solution to the Cauchy problem \eqref{1.5} in $[0, T]\times\R^3\times\R^3$ with  $\|\rho\|_{L^{\frac53}(\R^3)}<\infty\,.$ Then
		\begin{align*}
			\sup_{\bm{x},\bm{v}}\int_0^{t}\left| \bm{E}(s,X(s))\right| ds\leq C(T),
		\end{align*}
		where $X(s)$ (standing for $X(s;t,\bm{x} ,\bm{v} )$) and related $V(s)$ (standing for $V(s;t,\bm{x} ,\bm{v} )$) are the solutions to the following characteristic system for any fixed $(\bm x, \bm v)\in\R^3\times\R^3,$
		\begin{align}\label{charact}
			\begin{cases}
				\dot{X}(s;t,\bm{x} ,\bm{v} )=V(s;t,\bm{x} ,\bm{v})& \quad X(t;t,\bm{x} ,\bm{v} )=\bm{x} ,\\
				\dot{V}(s;t,\bm{x} ,\bm{v} )=\bm{E}\left( s, X(s)\right) & \quad V(t;t,\bm{x} ,\bm{v} )=\bm{v} .
			\end{cases}
		\end{align}
	\end{lemma}
	\begin{proof}
		For $t\geq\delta>0$ define
		\begin{align*}
			Q(t,\delta):=\sup_{\bm{x},\bm{v}}\int_{t-\delta}^{t}\left| \bm{E}(s,X(s))\right| ds.
		\end{align*}
		Lemma~\ref{lemma2.3} and Lemma~\ref{lemma4.2} yield
		\begin{align}\label{4.9}
			\begin{split}
				Q(t,\delta)&\leq \sup_{\bm{x},\bm{v}}\int_{t-\delta}^{t}\left| \bm{\overline{E}}(s,X(s))\right| ds+\sup_{\bm{x},\bm{v}}\int_{t-\delta}^{t}| \bm{\widehat{E}}(s,X(s))| ds\\&\leq \sup_{\bm{x},\bm{v}}\int_{t-\delta}^{t}\left| \bm{\overline{E}}(s, X(s))\right| ds+C(T)\delta.
			\end{split}
		\end{align}
		Thus we only need to estimate the following integral 
		\begin{align}\label{4.10}
			\int_{t-\delta}^{t}\left| \bm{\overline{E}}(s,X_*(s))\right| ds\leq \int_{t-\delta}^{t}\int_{\R^3}\int_{\R^3}\frac{f(s,\bm{y},\bm{v})}{\left|X_*(s)-\bm{y} \right|^{2} }d\bm{v}d\bm{y}ds, 
		\end{align}
		where $X_*(s), \, V_*(s)$ are characteristics starting from any fixed $(t, \bm x_*, \bm v_*).$ 
		
		For convenience, set $\Omega=[t-\delta,t]\times\R^3\times\R^3$. As in~\cite{ZChen}, we decompose $\Omega$ into the following three regions:
		\begin{align}\label{4.11}
			\begin{split}
				&G = \biggl\{ (s, \bm{y}, \bm{v}) \in \Omega : | \bm{v} - V_*(s)| \leq 5Q(t,\delta) \quad \text{ or } \quad  \left|\bm{v}-\frac{\bm{y}}{s+\alpha} \right|  \leq 5Q(t,\delta) \biggr\}, \\ 
				&B = \left\{ (s, \bm{y}, \bm{v}) \in \Omega\setminus G : | \bm{y} - X_*(s)| \leq b(\bm v)\right\},\\
				&U = \left\{ (s, \bm{y}, \bm{v}) \in \Omega\setminus G : | \bm{y} - X_*(s)| > b(\bm v)\right\},
			\end{split}
		\end{align}
		where  \[b(\bm v):=R\left(| \bm{v} - V_*(s)|\left(\frac{1}{1+\frac{s}{\alpha}}+\left|\bm{v}-\frac{\bm{y}}{s+\alpha} \right|^2 \right) \right)^{-1} \]
		and $R$ is a constant to be fixed. 
		
		{\bf Estimates on good set.} In the set $G$, we estimate the integral over this set by the boundedness of $G$ with respect to $\bm v$. Let \[\rho_{G}(s,\bm{y}):=\int_{G_v=\{\bm v: (s, \bm y, \bm v)\in G\}}f(s,\bm{y}, \bm v)d\bm v.\]
		By the initial condition $f_0(\bm y, \bm v)\leq C$ for any $( \bm y, \bm v).$  Through characteristics approach, we also have  $f(s, \bm y, \bm v)=f_0(X(0), V(0))\leq C.$ Thus,
		\[\|\rho_G\|_{L^\infty(\R^3)}\leq \|f\|_{L^\infty(\R^3)}\text{vol}(G_v)\leq C(T)Q^3(t,\delta).\]
		So interpolation inequalities further give
		\begin{align}\label{g-estimate}
			\begin{split}
				&\iiint_{G}\frac{f(s,\bm{y},\bm{v})}{\left|X_*(s)-\bm{y} \right|^{2} }d\bm{v}d\bm{y}ds\leq\int_{t-\delta}^{t}\int_{\R^3}\frac{\rho_{G}(s,\bm{y})}{\left|X_*(s)-\bm{y} \right|^{2}}d\bm{y}ds\\
				\leq& C\int_{t-\delta}^{t}\left\|\rho_{G} \right\|_{\frac{5}{3}}^{\frac{5}{9}}\left\|\rho_{G} \right\|_{L^\infty}^{\frac{4}{9}}ds\leq  C(T)\delta Q^{\frac43}(t,\delta).
			\end{split}
		\end{align}
		
		{\bf Estimates on bad set.} In the set $B$, we estimate the integral over this set by the decay property of $f_0$. We further divide the bad set $B$ into four regions:
		\begin{align*}
			&B_{1}=\left\lbrace(s,\bm{y},\bm{v})\in B:\left|\bm{v}-\frac{\bm{y}}{s+\alpha} \right|\geq| \bm{v} - V_*(s)| \geq 2Q(t,t)\right\rbrace, \\
			&B_{2}=\left\lbrace(s,\bm{y},\bm{v})\in B:\left|\bm{v}-\frac{\bm{y}}{s+\alpha} \right|\geq| \bm{v} - V_*(s)|,  | \bm{v} - V_*(s)|\leq  2Q(t,t)\right\rbrace, \\
			&B_{3}=\left\lbrace(s,\bm{y},\bm{v})\in B:| \bm{v} - V_*(s)|\geq\left|\bm{v}-\frac{\bm{y}}{s+\alpha} \right| \geq 2Q(t,t)\right\rbrace ,\\
			&B_{4}=\left\lbrace(s,\bm{y},\bm{v})\in B:| \bm{v} - V_*(s)|\geq\left|\bm{v}-\frac{\bm{y}}{s+\alpha} \right|, \left|\bm{v}-\frac{\bm{y}}{s+\alpha} \right|\leq  2Q(t,t)\right\rbrace .
		\end{align*}
		On $B_1\cup B_3$, we will use the decay property of $f_0$ to control the integral. As derived in \eqref{3.3}--\eqref{3.6}, for characteristics $X(\theta), V(\theta)$ starting from $(s, \bm y, \bm v)$, we have
		\begin{align*}
			\left|V(0)-\frac{X(0)}{\alpha}\right| &\geq\left|\bm{v}-\frac{\bm{y}}{s+\alpha} \right|-\int_{0}^{s}\left| \bm{E}(\theta,X(\theta))\right| d\theta \geq \left|\bm{v}-\frac{\bm{y}}{s+\alpha} \right|-Q(t,t)\\
			&  \geq\frac{1}{2}\left|\bm{v}-\frac{\bm{y}}{s+\alpha} \right|,
		\end{align*}
		which then by the decay property of $f_0$ implies that
		\begin{align*}
			f(s,\bm{y},\bm{v})=f_0(X(0), V(0))\leq \frac{C}{\left(1+\left|\bm{v}-\frac{\bm{y}}{s+\alpha} \right|  \right)^{\gamma} }.
		\end{align*}
		To estimate the contributions from $B_{1}$ and $B_3$, we apply the above bound on $f(s,\bm y,\bm v)$ to get that
		\begin{align*}
			\begin{split}
				&\left(\iiint _{B_1}+\iiint _{B_3}\right)  \frac{f (s, \bm{y}, \bm{v})}{\left|X_{*}(s)-\bm{y} \right|^{2} } d\bm{y}d\bm{v}ds \\
				\leq &\left( \iiint_{B_1}+\iiint_{B_3}\right) \frac{C}{\left|X_{*}(s)-\bm{y}  \right|^{2}\left(1+\left|\bm{v}-\frac{\bm{y}}{s+\alpha} \right|  \right)^{\gamma} } d\bm{y}d\bm{v}ds\\
				\leq&\iiint_{B_1}\frac{C}{\left|X_{*}(s)-\bm{y}  \right|^{2}\left(1+\left|\bm{v}-V_{*}(s) \right|  \right)^{\gamma} } d\bm{y}d\bm{v}ds\\
				&\quad +\iiint_{B_3} \frac{C}{\left|X_{*}(s)-\bm{y} \right|^{2}\left(1+\left|\bm{v}-\frac{\bm{y}}{s+\alpha} \right|  \right)^{\gamma} } d\bm{y}d\bm{v}ds,
			\end{split}
		\end{align*}
		where we have used the definition of $B_1, \, B_3$ to get the last inequality.  Furthermore, by
		the definition of  $B$, we have in $B_1\subset B,$ 
		\begin{equation}\label{b1b2-yx-bound}
			\begin{split}
				|\bm y-X_*(s)|\leq& R\left(\Big(\frac{1}{1+\frac{s}{\alpha}}+\left| \bm v-\frac{\bm y}{s+\alpha} \right| ^2\Big)|\bm v- V_*(s)|\right)^{-1}\\
				\leq& R\left(\Big(\frac{1}{1+\frac{s}{\alpha}}+|\bm v-V_*(s) |^2\Big)|\bm v- V_*(s)|\right)^{-1}.
			\end{split}
		\end{equation}
		Making the change of variables $\bm{v}=\bm w+V_{*}(s), \bm{y}=\bm{y}$, we integrate with respect to $\bm y$ first and  get that
		\begin{align*}
			&\iiint_{B_1}\frac{C}{\left|X_{*}(s)-\bm{y}  \right|^{2}\left(1+\left|\bm{v}-V_{*}(s) \right|  \right)^{\gamma} } d\bm{y}d\bm{v}ds\\
			\leq&R \int_{t - \delta }^{t}  \int_{\R^3} \frac{C}{(\frac{1}{1+\frac{s}{\alpha}}+|\bm w|^2)|\bm w|(1+|\bm w|)^{\gamma}} d\bm{\bm w}ds \\\leq& C\delta R.
		\end{align*}
		Similarly,  in $B_3\subset B,$ we have 
		\begin{equation}\label{b3b4-yx-bound}
			\begin{split}
				|\bm y-X_*(s)|\leq& R\left(\Big(\frac{1}{1+\frac{s}{\alpha}}+\left| \bm v-\frac{\bm y}{s+\alpha} \right| ^2\Big)|\bm v- V_*(s)|\right)^{-1}\\
				\leq& R\left(\Big(\frac{1}{1+\frac{s}{\alpha}}+\left|\bm v-\frac{\bm y}{s+\alpha} \right|^2\Big)\left|\bm v-\frac{\bm y}{s+\alpha} \right|\right)^{-1}.
			\end{split}
		\end{equation}
		Hence for the integral over $B_3$, we make the change of variables  $\bm{v}=\bm{w}+\frac{\bm{y}}{s+\alpha}, \bm{y}=\bm{x}$ and integrate with respect to $\bm y$ first and have that
		\begin{align*}
			&\iiint_{B_3} \frac{C}{\left|X_{*}(s)-\bm{y} \right|^{2}\left(1+\left|\bm{v}-\frac{\bm{y}}{s+\alpha} \right|  \right)^{\gamma} } d\bm{y}d\bm{v}ds\\
			\leq&R \int_{t - \delta }^{t}  \int_{\R^3} \frac{C}{(\frac{1}{1+\frac{s}{\alpha}}+|\bm w|^2)|\bm w|(1+|\bm w|)^{\gamma}} d\bm{\bm w}ds \\\leq& C\delta R.
		\end{align*}
		Hence we obtain that
		\begin{equation}\label{b1b3-bound}
			\left(\iiint _{B_1}+\iiint _{B_3}\right)  \frac{f (s, \bm{y}, \bm{v})}{\left|X_{*}(s)-\bm{y} \right|^{2} } d\bm{y}d\bm{v}ds \leq C\delta R.
		\end{equation}
		
		To estimate the contributions from $B_{2}\cup B_{4}$, we use the $L^\infty$ bound of $f(s, \bm y, \bm v)$ and the boundedness of both sets to control them. Indeed, in $B_2$, using \eqref{b1b2-yx-bound}, making the change of variables $\bm{v}=\bm w+V_{*}(s), \bm{y}=\bm{y}$, we have
		\begin{equation}\label{b2-bound}
			\begin{split}
				&\iiint_{B_2}\frac{f (s, \bm{y}, \bm{v})}{\left|X_{*}(s)-\bm{y} \right|^{2} } d\bm{y}d\bm{v}ds \\
				\leq& R \int_{t - \delta }^{t}  \int_{|\bm w|\leq 2Q(t,t)} \frac{C}{(\frac{1}{1+\frac{s}{\alpha}}+|\bm w|^2)|\bm w|} d\bm{w}ds \\\leq&C\delta R\left[\ln(1+Q(t,t))+\ln\left(1+\frac{t}{\alpha} \right)+1  \right] ,
			\end{split}
		\end{equation}   
		Similarly, in $B_4$, using \eqref{b3b4-yx-bound}, making the change of variables $\bm{v}=\bm w+\frac{\bm y}{s+\alpha}, \bm{y}=\bm{y}$, we also have
		\begin{equation}\label{b4-bound}
			\begin{split}
				&\iiint_{B_4}\frac{f (s, \bm{x}, \bm{v})}{\left|X_{*}(s)-\bm{y} \right|^{2} } d\bm{y}d\bm{v}ds 
				\leq C\delta R\left[\ln(1+Q(t,t))+\ln\left(1+\frac{t}{\alpha} \right)+1  \right].
			\end{split}
		\end{equation}
		Putting \eqref{b1b3-bound}, \eqref{b2-bound} and \eqref{b4-bound} together, we conclude that
		\begin{align}\label{b-bound}
			\iiint_{B}\frac{f(s,\bm{y},\bm{v})}{\left|X(s,t,\bm{x}_{*},\bm{v}_{*})-\bm{y} \right|^{2} }d\bm{v}d\bm{y}ds\leq C\delta R\left[\ln(1+Q(t,t))+\ln\left(1+\frac{t}{\alpha} \right)+1  \right] .
		\end{align}
		
		{\bf Estimates on ugly set.}  In the set $U$, we use the characteristics to estimate the factor $|X_*(s)-\bm y|$ in the integrand.  So we consider the characteristics $X(\theta; t, \bm x, \bm w)$ and $V(\theta; t, \bm x, \bm w)$ such that $\bm{y}=X(s;t,\bm{x},\bm{w})$ and $\bm{v}=V(s;t,\bm{x},\bm{w})$ for some $(\bm x, \bm w).$ Since the characteristic flow preserves phase-space volume, we obtain
		\begin{align}\label{4.12}
			\iiint_{U}\frac{f(s,\bm{y},\bm{v})}{\left|X_{*}(s)-\bm{y} \right|^{2} }d\bm{v}d\bm{y}ds=\iiint_{U}\frac{f(t,\bm{x},\bm{w})}{\left|X_{*}(s)-X(s)\right|^{2} }dsd\bm{w}d\bm{x}.
		\end{align}
		As derived in \eqref{3.4}--\eqref{3.5}, after integrating \eqref{3.3} over $[s, t]$ then dividing $(t+\alpha)$ in both sides of the resulting equation, we obtain
		\begin{align*}
			\left|\bm w-\frac{\bm x}{t+\alpha}-\left( V(s)-\frac{X(s)}{s+\alpha}\right) \right|\leq \left|\frac{s-t}{t+\alpha}V(s)-\frac{s-t}{(s+\alpha)(t+\alpha)}X(s)\right|+Q(t,t-s)
		\end{align*}
		Hence for any $t-\delta\leq s\leq t,$ we get
		\begin{align*}
			\left|\bm{w}-\frac{\bm{x}}{t+\alpha}-\left(V(s)-\frac{X(s)}{s+\alpha} \right)  \right| \leq \frac{\delta}{t+\alpha}\left|V(s)-\frac{X(s)}{s+\alpha}\right|+Q(t,\delta),
		\end{align*}
		Since for any $(s, \bm y, \bm v)=(s, X(s), V(s))\in U$,  we have
		\[\left|V(s)-\frac{X(s)}{s+\alpha}\right|\geq 5Q(t, \delta), \]
		which then gives
		\begin{align}\label{xv-low-1}
			\frac{5}{7}\left|\bm{w}-\frac{\bm{x}}{t+\alpha}\right|\leq \left|V(s)-\frac{X(s)}{s+\alpha} \right| \leq \frac{5}{3}\left|\bm{w}-\frac{\bm{x}}{t+\alpha}\right|,
		\end{align}
		provided $0<\delta\leq\frac t5$. Similarly, for any $(s, \bm y, \bm v)=(s, X(s), V(s))\in U$,  we have
		\[|V(s)-V_*(s)|\geq 5Q(t, \delta)\,.\]
		Besides, integration of the characteristic equation for $V$ also implies
		\begin{align*}
			\left|V(s)-V_{*}(s)-(\bm{w}-\bm{v_{*}})  \right|\leq 2Q(t,\delta) .
		\end{align*}
		Consequently,
		\begin{align}\label{xv-low-2}
			\frac{5}{7}\left|\bm{w}-\bm{v_{*}} \right| \leq \left|V(s)-V_{*}(s) \right|  \leq \frac{5}{3}\left|\bm{w}-\bm{v_{*}} \right|.
		\end{align}
		
		Now we are ready to bound the length of the vector
		\[Y(s):=X(s)-X_*(s) \]
		from below. Note that
		\begin{align*}
			\dot{Y}(s)=V(s)-V_*(s),\quad \ddot{Y}(s)=E(s, X(s))-E(s, X_*(s)).
		\end{align*}
		Taking $s_{0}\in [t-\delta,t]$ such that
		\begin{align*}
			\left|Y(s_{0}) \right|=\min\left\lbrace\left|Y(s) \right|: t-\delta\leq s\leq t  \right\rbrace,
		\end{align*}
		we expand $Y(s)$ around $s=s_0$ to get that
		\[Y(s)=Y(s_0)+\dot{Y}(s_0)(s-s_0)+\int_{s_0}^s(s-\theta)\ddot{Y}(\theta)d\theta,\]
		which then implies that
		\begin{align}\label{4.14}
			|Y(s)|\geq |Y(s_0)+(s-s_0)Y'(s_{0})|-2|s-s_0|Q(t,\delta).
		\end{align}
		Since $|Y(s_0)|$ minimizes $|Y(s)|$,  we  obtain that
		\begin{align*}
			(s-s_0)Y'(s_{0})\cdot Y(s_0)\geq 0,
		\end{align*}
		and then
		\begin{align*}
			|Y(s_0)+(s-s_0)Y'(s_{0})|^2\geq |s-s_0|^2|Y'(s_{0})|^2.
		\end{align*}
		Thus using \eqref{xv-low-2}, we further obtain
		\begin{align}\label{4.15}
			|Y(s_0)+(s-s_0)Y'(s_{0})|\geq |s-s_0||Y'(s_{0})|\geq\frac{5}{7}|s-s_0||\bm{w}-\bm{v_{*}}|,
		\end{align}
		From the definition of $U$ and \eqref{xv-low-2}, we also have
		\begin{align*}
			Q(t,\delta)\leq\frac{1}{5}\left|V(s)-V_{*}(s)\right|\leq \frac{1}{3}|\bm{w}-\bm{v_{*}}|,
		\end{align*}
		which along with \eqref{4.14} and \eqref{4.15} implies that
		\begin{align}\label{ys-low-1}
			|Y(s)|\geq\frac{1}{21}|s-s_0||\bm{w}-\bm{v_{*}}|.
		\end{align}
		Moreover, from the definition of $U$, we also get
		\begin{equation}\label{ys-low-2}
			\begin{split}
				|Y(s)|\geq& b(\bm v)=R\left(| V(s) - V_*(s)|\left(\frac{1}{1+\frac{s}{\alpha}}+\left|V(s)-\frac{X(s)}{s+\alpha} \right|^2 \right) \right)^{-1}\\
				\geq&CR\left(|\bm w-\bm v_*|\left(\frac{1}{1+\frac{t}{\alpha}}+\left|\bm w-\frac{\bm x}{t+\alpha} \right|^2 \right) \right)^{-1}=:b_0(\bm w)\,
			\end{split}
		\end{equation}
		where we have used \eqref{xv-low-1}, \eqref{xv-low-2} and $\frac45t\le t-\delta\le s\le  t$ for $\delta<\frac15t.$ 
		Thus, first using \eqref{ys-low-2}, then making the change of variable $\theta=|s-s_0||\bm w-\bm v_*|$ and using \eqref{ys-low-1}, we derive that
		\begin{align*}
			\int_{t-\delta}^{t}\frac{1}{|Y(s)|^2}ds\leq& \int_{t-\delta}^{t}\frac{C}{|s-s_0|^2|\bm w-\bm v_*|^2}ds\\
			\leq&\frac{C}{|\bm w-\bm v_*|}\left(\int_0^{b_0(\bm w)}\frac{1}{b_0^2(\bm w)}d\theta+\int_{b_0(\bm w)}^\infty\frac1{\theta^2}d\theta\right)\\
			\leq&\frac{C(T)}{R}\left(1+ \left|\bm{w}-\frac{\bm{x}}{t+\alpha}\right|^2\right)\,.
		\end{align*}
		Inserting the above bound into \eqref{4.12}, using Lemma~\ref{lemma4.2}, we obtain 
		\begin{equation}\label{u-bound}
			\begin{split}
				\iiint_{U}\frac{f(s,\bm{x},\bm{w})}{\left|X(s)-X_{*}(s)\right|^{2} }d\bm{w}d\bm{x}ds&\leq \frac{C(T)}{R}\int_{\R^3}\int_{\R^3}\left(1+ \left|\bm{w}-\frac{\bm{x}}{t+\alpha}\right|^2\right)f(s,\bm{x},\bm{w})d\bm{w}d\bm{x}\\
				&\leq \frac{C(T)}{R}.
			\end{split}
		\end{equation}
		Combining this with \eqref{g-estimate}, \eqref{b-bound} and \eqref{u-bound}, we conclude that
		\begin{align*}
			&\iiint_{\Omega}\frac{f(s,\bm{y},\bm{v})}{\left|X_{*}(s)-\bm{y} \right|^{2} }d\bm{v}d\bm{y}ds\\
			\leq& C(T)\delta Q ^{\frac{4}{3}}(t,\delta)+C(T)\delta R\left[\ln(1+Q(t,t))+\ln\left(1+\frac{t}{\alpha} \right)+1 \right]+\frac{C(T)}{R}. 
		\end{align*}
		To minimize the right-hand side, we choose $R=\left[\delta\left( \ln(1+Q(t,t))+\ln\left(1+\frac{t}{\alpha} \right)+1  \right) \right]^{-\frac{1}{2}}$. Substituting this choice into the preceding estimate and using \eqref{4.9}, we obtain
		\begin{align}\label{4.17}
			Q(t,\delta)&\leq C_{T}\left\lbrace\delta\left(1+Q(t,\delta) \right)^{\frac{4}{3}}+ \left[\delta\left( \ln(1+Q(t,t))+\ln\left(1+\frac{t}{\alpha} \right)+1  \right) \right]^{\frac{1}{2}} \right\rbrace.
			%		\\&\leq C_{T}\left\lbrace\delta\left(1+Q(t,\delta) \right)^{\frac{4}{3}}+ \left[\delta\left( \ln(1+Q(t,t))+\ln\left(1+\frac{t}{\alpha} \right)+1  \right) \right]^{\frac{1}{2}} \right\rbrace.
		\end{align}
		
		We next estimate $Q(t, t)$ from \eqref{4.17}. In fact, if for any $\delta\in[0, t/5]$, then we have
		\begin{align}\label{q-bound-1}
			Q(t,\delta)\leq C(T) \left[\delta\left( \ln(1+Q(t,t))+\ln\left(1+\frac{t}{\alpha} \right)+1  \right) \right]^{\frac{1}{2}}\,.
		\end{align}
		Otherwise, by the continuity of $Q(t,\delta)$ with respect to $\delta$, we define the first $\delta^*(t)$ by
		\begin{align*}
			\delta^{*}(t)=\inf\left\lbrace\delta\in (0,t/5]:\delta\left(1+Q(t,\delta) \right)^{\frac{4}{3}}=\left[\delta\left( \ln(1+Q(t,t))+\ln\left(1+\frac{t}{\alpha} \right)+1  \right) \right]^{\frac{1}{2}} \right\rbrace ,
		\end{align*}
		which means that
		\begin{align}\label{4.19}
			\delta^{*}(t)\left(1+Q(t,\delta^{*}(t)) \right)^{\frac{4}{3}}=\left[\delta^{*}(t)\left( \ln(1+Q(t,t))+\ln\left(1+\frac{t}{\alpha} \right)+1  \right) \right]^{\frac{1}{2}}.
		\end{align}
		Hence for any $\delta\in(0,\delta^{*}(t)]$, we have
		\begin{align}\label{delta-property}
			Q(t,\delta)\leq C(T) \left[\delta\left( \ln(1+Q(t,t))+\ln\left(1+\frac{t}{\alpha} \right)+1  \right) \right]^{\frac{1}{2}}.
		\end{align}
		So we get
		\begin{align}\label{q*-bound}
			\begin{split}
				1+Q(t,\delta^{*}(t))&\leq C(T)\left[\delta^{*}(t)\left( \ln(1+Q(t,t))+\ln\left(1+\frac{t}{\alpha} \right)+1  \right) \right]^{\frac{1}{2}}+1\\
				&\leq C(T)\left(\delta^{*}(t)+1 \right)^{\frac{1}{2}}\left[\left( \ln(1+Q(t,t))+\ln\left(1+\frac{t}{\alpha} \right)+1  \right)  \right] ^{\frac{1}{2}} .
			\end{split}
		\end{align}
		Note that \eqref{4.19} implies
		\begin{align}\label{4.20}
			\left(1+Q(t,\delta^{*}(t)) \right)=\frac{\left[\left( \ln(1+Q(t,t))+\ln\left(1+\frac{t}{\alpha} \right)+1  \right) \right]^{\frac{3}{8}}}{(\delta^{*}(t))^{\frac{3}{8}}},
		\end{align}
		Substituting \eqref{4.20} into \eqref{q*-bound} yields
		%\begin{align*}
		%	\frac{\left[\left( \ln(1+Q(t,t))+\ln\left(1+\frac{t}{\alpha} \right)+1  \right) \right]^{\frac{3}{8}}}{(\delta^{*}(t))^{\frac{3}{8}}}\leq C_{T}\left(\delta^{*}(t)+1 \right)^{\frac{1}{2}}\left[\left( \ln(1+Q(t,t))+\ln\left(1+\frac{t}{\alpha} \right)+1  \right)  \right] ^{\frac{1}{2}} .
		%\end{align*}
		%If $0<\delta^{*}(t)\leq 1$, we have
		\begin{align*}
			\delta^{*}(t) \geq C_0(T)\left[\left( \ln(1+Q(t,t))+\ln\left(1+\frac{t}{\alpha} \right)+1  \right) \right]^{-\frac{1}{3}}=:\delta_{0}(t)
		\end{align*}
		where we denoted the obtained lower bound of $\delta^*(t)$ by  $\delta_{0}(t)$.
		Furthermore, by \eqref{delta-property}, we get for any $t\geq0$ that
		\begin{align*}
			\begin{split}
				Q(t,\delta_{0}(t))&\leq C(T)\left[\delta_{0}(t)\left( \ln(1+Q(t,t))+\ln\left(1+\frac{t}{\alpha} \right)+1  \right) \right]^{\frac{1}{2}}\\&\leq C(T)\left[\left( \ln(1+Q(t,t))+\ln\left(1+\frac{t}{\alpha} \right)+1  \right) \right]^{\frac{1}{3}}:=C(T)A(t).
			\end{split}
		\end{align*}
		Since $\delta_{0}(t)$ is nonincreasing in $t$, the preceding estimate gives
		\begin{align*}
			Q(s,\delta_{0}(t))&\leq Q(s,\delta_{0}(s))\leq C(T)A(s)\leq C(T) A(t)
			%C_{T}\left[\left( \ln(1+Q(s,s))+\ln\left(1+\frac{s}{\alpha} \right)+1  \right) \right]^{\frac{1}{3}}\\&\leq C_{T}\left[\left( \ln(1+Q(t,t))+\ln\left(1+\frac{t}{\alpha} \right)+1  \right) \right]^{\frac{1}{3}},
			%	
		\end{align*}
		for any $s\in[0,t]$. Now, we divide the time interval $[0,t]$ into pieces: $[0,t-n\delta_{0}]\cup...\cup [t-2\delta_{0},t-\delta_{0}]\cup[t-\delta_{0},t]$, where $n=\left[\frac{t}{\delta_{0}} \right] $, then we can obtain
		\begin{align*}
			Q(t,t)\leq &Q(t,\delta_{0})+Q(t-\delta_{0},\delta_{0})+...+Q(t-n\delta_{0},t-n\delta_{0})\leq C(T)(n+1)A(t)\\
			\leq &C(T)(t+1)A(t)^2,
		\end{align*}
		since $Q(t-n\delta_{0},t-n\delta_{0})\leq Q(\delta_{0},\delta_{0})$. Consequently, by $A(t)^2$ is sublinear with respect to $Q(t, t)$, we conclude that 
		\begin{align*}
			Q(t,t)\leq C(T)(1+t)\left[1+\ln(1+t) \right]^{\frac{2}{3}}.
		\end{align*}
	\end{proof}
	Now we are in a position to establish the $C^1$ estimate of $f$. 
	\begin{lemma}\label{derivative-bound}
		Let $T>0$, and suppose that $f$ is a classical solution to the Cauchy problem \eqref{1.5} in $[0, T]\times\R^3\times\R^3$ with  $\|\rho\|_{L^{\frac53}(\R^3)}<\infty\,.$ Then
		\begin{align*}
			\|f\|_{C^1([0, T]\times\R^3\times\R^3)}+\|\rho\|_{C^1([0, T]\times\R^3)}+\|\bm E\|_{C^1([0, T]\times\R^3)}\leq C(T).
		\end{align*}
	\end{lemma}
	\begin{proof}
		Arguing as in the derivation of \eqref{3.6}, using Lemma~\ref{electricity-l1}, we obtain
		\begin{equation}\label{x0v0-xv}
			\begin{split}
			\left|\bm{v}-\frac{\bm{x}}{t+\alpha} \right|\leq& \left|V(0)-\frac{X(0)}{\alpha} \right|+\int_{0}^{T}\left| \bm{E}(s,X(s))\right| ds\\
			\leq& \left|V(0)-\frac{X(0)}{\alpha} \right|+C(T).
			\end{split}
		\end{equation}
		Along the characteristics, we obtain
		\begin{align*}
			f(t,\bm{x},\bm{v})=f_{0}\left( X(0),V(0)\right).
		\end{align*}
		From \eqref{1.6} and \eqref{x0v0-xv}, we have
		\begin{align*}
			f(t,\bm{x},\bm{v})\left(1+\left|\bm{v}-\frac{\bm{x}}{t+\alpha} \right|  \right)^{\gamma} \leq C(T) f_{0}\left( X(0),V(0)\right) \left(1+\left|V(0)-\frac{X(0)}{\alpha} \right|  \right)^{\gamma} 
		\end{align*}
		Consequently,
		\begin{align}\label{f-bound}
			f(t,\bm{x},\bm{v})\leq C(T)\left(1+\left|\bm{v}-\frac{\bm{x}}{t+\alpha} \right|  \right)^{-\gamma} \leq C(T),
		\end{align}
		which then implies
		\begin{equation}\label{rho-c0-bound}
			\rho(t, \bm x)=\int_{\R^3}f(t,\bm{x},\bm{v})d\bm v\leq C(T) \int_{\R^3}\left(1+\left|\bm{v}-\frac{\bm{x}}{t+\alpha} \right|  \right)^{-\gamma}d\bm v\leq C(T)\,.
		\end{equation}
		Moreover, from Proposition~\ref{lemma2.2}, Lemma~\ref{lemma2.1} and Lemma~\ref{lemma2.3}, we obtain
		\begin{equation}\label{uc1-bound}
			\|U\|_{L^\infty(\R^3)}\leq C(T), \quad \|\bm E(x, t)\|_{L^\infty(\R^3)}\leq C(T).
		\end{equation}
%		Similarly to \eqref{f-bound}, by differentiating the Vlasov equation with respect to $\bm v$, we can also get the bound 
%		\begin{align}\label{fv-bound}
%			|\nabla_{\bm v}f(t,\bm{x},\bm{v})|\leq C(T)\left(1+\left|\bm{v}-\frac{\bm{x}}{t+\alpha} \right|  \right)^{-\gamma} \leq C(T).
%		\end{align}

		Next we bound the derivatives with respect to $\bm x$ and $\bm v.$ Differentiating the Vlasov equation with respect to $\bm x$ and $\bm v$, we have
		\begin{align*}
			&\partial_t(\partial_{\bm x}f)+\bm v\cdot\nabla_{\bm x}(\partial_{\bm x}f)+\bm E\cdot\nabla_{\bm v}(\partial_{\bm x} f)=-\partial_{\bm x}\bm E\nabla_{\bm v}f;\\
			&\partial_t(\partial_{\bm v}f)+\bm v\cdot\nabla_{\bm x}(\partial_{\bm v}f)+\bm E\cdot\nabla_{\bm v}(\partial_{\bm v} f)=-\nabla_{\bm x}f;
		\end{align*}
	Set
	\[G(t)=1+\sup_{\bm x, \bm v}\left(1+\left|\frac{\bm x}{t+\alpha}-\bm v\right|\right)^{\gamma}(|\nabla_{\bm x}f|+|\nabla_{\bm v}f|).\]
		Integrating along the characteristics and using \eqref{x0v0-xv} and \eqref{1.6}, we get
		\begin{align}\label{fvfx-1}
			\frac{d}{dt}G(t)\leq C(T)(1+\|\nabla \bm E\|_{L^\infty(\R^3)})G
		\end{align}
	It is not hard to get that
		\begin{equation}\label{rhox-bound-1}
			\|\nabla_{\bm x}\rho\|_{L^\infty(\R^3)}(t)\leq  C(T)G(t).
		\end{equation}
		By Lemma~\ref{lemma2.4}, using \eqref{uc1-bound} and \eqref{rhox-bound-1}, we further obtain
		\begin{equation}\label{rhox-bound-2}
			\|\nabla_x \bm E\|_{L^\infty(\R^3)}(t)\leq C(T)(1+\ln G(t))
		\end{equation}
%		Combining this with \eqref{rhox-bound-1} and \eqref{rhox-bound-2}, applying Gronwall's inequality we obtain that
%		\begin{equation}\label{rhox-ex-bound}
%			\|\partial_x \bm E\|_{L^\infty(\R^3)}(t)\leq C(T),\quad \|\partial_{\bm x}\rho\|_{L^\infty(\R^3)}(t)\leq  C(T).
%		\end{equation}
		Inserting \eqref{rhox-bound-2} into \eqref{fvfx-1}, we obtain
		\begin{equation}\label{fvfx-2}
			\frac{d}{dt}G(t)\leq C(T)G(t)(1+\ln G(t)),\text{ i. e.} \frac{d}{dt}(1+\ln G(t))\leq C(T)(1+\ln G(t))
		\end{equation}
		Then  Gronwall's inequality gives the bounds on $\nabla_{\bm x}f$ and $\nabla_{\bm v}f$. Further by \eqref{rhox-bound-2}, we get the bound on $\nabla_{\bm x}\bm E$, which then gives the conclusions.
	\end{proof}
	
	It remains to prove uniqueness.
	\begin{lemma}\label{lem-unique}
		Let $T>0$, and suppose that $f_{1}(t, \bm{x},\bm{v})$ and $f_2(t, \bm x, \bm v)$ are two classical solutions to the Cauchy problem \eqref{1.5} in $[0, T]\times\R^3\times\R^3$ with  $\|\rho\|_{L^{\frac53}(\R^3)}<\infty\,$ and the same initial data. Then for any $(t, \bm x, \bm v)\in[0, T]\times\R^3\times\R^3\,, $ $f_{1}(t, \bm{x},\bm{v})=f_2(t, \bm x, \bm v)$.
	\end{lemma}
	\begin{proof}
		Fix $T>0$ and let $\left( U_i, \bm{E}_{i}\right) $, $i=1,2$ be corresponding defined functions through $f_i$.
		%	\begin{equation*}
			%		\begin{cases}
				%			\partial_t f_{i}+\bm{v}\cdot\nabla_x f_{i}+\bm{E_{i}}\cdot\nabla_v f_{i}=0,
				%			\\
				%			\bm{E_{i}}(t,\bm{x})=-\nabla_{\bm{x}}U_{i},
				%			\\
				%			\Delta U_{i}=F(\bm{x},U_{i})-\rho_{i},\\
				%			\rho_{i}(t,\bm{x})=\int_{\R^3}f_{i}(t,\bm{x},\bm{v})d\bm{v},
				%			\\
				%			f_{i}(0,\bm{x},\bm{v})=f_0(\bm{x},\bm{v}), i=1,2.
				%		\end{cases}
			%	\end{equation*}
		Define
		\begin{align*}
			E(t):= \int_{0}^{t}\left\| (\bm E_{1}-\bm E_{2})\right\|_{L^{\infty}(\R^3)}(\theta)d\theta.
		\end{align*}
		For $i = 1, 2$, let $\left(X_i,V_i \right) $ denote the characteristics starting from $(t,\bm{x}, \bm{v})$ at time $t$:
		\begin{align*}
			\begin{cases}
				\dot{X}_{i}(s;t,\bm{x},\bm{v})=V_{i}(s;t,\bm{x},\bm{v})& \quad X_{i}(t;t,\bm{x},\bm{v})=\bm{x},\\
				\dot{V}_{i}(s;t,\bm{x},\bm{v})=\bm{E}_{i}\left( s,X_{i}(s)\right) & \quad V_{i}(t;t,\bm{x},\bm{v})=\bm{v}.
			\end{cases}
		\end{align*}
		Subtracting the two transport equations gives
		\begin{align*}
			\partial_t \left( f_{1}-f_{2}\right) +\bm{v}\cdot\nabla_x \left( f_{1}-f_{2}\right)+\bm{E_{1}}\cdot\nabla_v \left( f_{1}-f_{2}\right)=-\left(\bm{E_{1}}-\bm{E_{2}} \right) \cdot \nabla_{\bm{v}}f_{2}.
		\end{align*}
		Integrating along the characteristic $(X_1(s), V_1(s))$ and using the decay of $\nabla_{\bm v} f_2$, we obtain
		\begin{align*}
			|f_{1}(t,\bm{x},\bm{v})-f_{2}(t,\bm{x},\bm{v})|\leq &\int_{0}^{t}\left| (\bm{E_{1}}-\bm{E_{2}}) \left(s,X_{1}(s) \right)\right|\cdot |\nabla_{\bm{v}}f_{2}(0,X_{1}(0),V_{1}(0))|ds\\
			\leq&\frac{L_0 E(t)}{\left(1+\left|V_1(0)-\frac{X_1(0)}{s+\alpha}\right|\right)^{\gamma}} \leq \frac{C(T)E(t)}{\left(1+\left|\bm{v}-\frac{\bm{x}}{t+\alpha} \right|  \right)^{\gamma}}.
		\end{align*}
		where we have used the following estimate derived from the same calculations as in \eqref{3.3}-\eqref{3.8} and  Lemma~\ref{lemma4.2}:
		\begin{align*}
			C(T)\left( 1+\left|V(s)-\frac{X(s)}{s+\alpha}\right|\right)  \geq\left|\bm{v}-\frac{\bm{x}}{t+\alpha} \right|+1\,.
		\end{align*}
		Thus
		\begin{align*}
			\left|\rho_{1}(t,\bm{x})- \rho_{2}(t,\bm{x})\right|\leq \int_{\R^3}|f_{1}(t,\bm{x},\bm{v})-f_{2}(t,\bm{x},\bm{v})|d\bm v\leq C(T)E(t),
		\end{align*}
		since $\gamma>3.$
		
		Next, let $\left(X^{+}_i(s), V^{+}_i(s) \right) $ denote the forward characteristics starting from $(0, \bm{x}, \bm{v})$:
		\begin{align*}
			\begin{cases}
				\dot{X}^{+}_{i}(s;0,\bm{x},\bm{v})=V^{+}_{i}(s; 0,\bm{x},\bm{v})& \quad X^{+}_{i}(0;0,\bm{x},\bm{v})=\bm{x},\\
				\dot{V}^{+}_{i}(s;0,\bm{x},\bm{v})=\bm{E}_{i}\left( s, X^{+}_{i}(s)\right) & \quad V^{+}_{i}(0;0,\bm{x},\bm{v})=\bm{v},
			\end{cases}
		\end{align*}
		and define
		\begin{align*}
			D(t):=\sup_{\bm{x},\bm{v}}\left( \left|X^{+}_{1}(t; 0,\bm{x},\bm{v})-X^{+}_{2}(t; 0,\bm{x},\bm{v}) \right|+\left|V^{+}_{1}(t; 0,\bm{x},\bm{v})-V^{+}_{2}(t; 0,\bm{x},\bm{v}) \right|  \right)\,.
		\end{align*}
		Integrating the difference of the two characteristic
		systems yields
		\begin{align*}
			&\left|X^{+}_{1}(t)-X^{+}_{2}(t) \right|+\left|V^{+}_{1}(t)-V^{+}_{2}(t) \right|\\
			\leq& \int_{0}^{t}\left|V^{+}_{1}(\tau)-V^{+}_{2}(\tau) \right|d\tau+\int_{0}^{t}	\left|\bm{E}_{1}\left( \tau,X^{+}_{1}(\tau)\right) -\bm{E}_{2}\left( \tau,X^{+}_{2}(\tau)\right) \right|d\tau.
		\end{align*}
		Note that
		\begin{align*}
			&\left|\bm{E}_{1}\left( t,X^{+}_{1}(t)\right) -\bm{E}_{2}\left( t,X^{+}_{2}(t)\right) \right|\\
			\leq&\left|\bm{E}_{1}\left( t,X^{+}_{1}(t)\right) -\bm{E}_{2}\left( t,X^{+}_{1}(t)\right)  \right|+C(T) \left|X^{+}_{1}(t)-X^{+}_{2}(t) \right|,
		\end{align*}
		where we apply Lemma~\ref{lemma2.4} to bound $\left\|  \nabla\bm{E}_{2}\right\|_{L^{\infty}(\R^3)}.$
		So we have
		\begin{align*}
			D(t)\leq C(T)\int_{0}^{t}D(s)ds+ E(t).
		\end{align*}
		Since $E(t)$ is nondecreasing, Gronwall's inequality can be applied to get that
		\begin{align}\label{d-bound}
			D(t)\leq C(T)E(t).
		\end{align}
		
		We then again decompose the electric potential and field to bound $\bm E_1-\bm E_2$.
		\begin{align*}
			U_i=\overline{U_i}+\widehat{U_i},\quad	-\Delta \overline{U_i}=\rho_i\,.
		\end{align*}
	Let  $\chi(\bm z)$ be a smooth cut-off function supported in $|\bm z|\leq 2$ and 
		\begin{align*}
			\overline{\bm{E}_1}-\overline{\bm{E}_2}=\frac{1}{4\pi}\int_{\R^3} \frac{1}{|\bm{z}-\bm{y}|^2}  \left(\rho_{1}(t,\bm{y})- \rho_{2}(t,\bm{y})\right) d\bm{y}
			:=I_1+I_2
		\end{align*}
		where
		\begin{align*}
			|I_1|:=&\frac{1}{4\pi}
			\left|\int_{\R^3} \frac{\chi(\bm z-\bm y)}{|\bm{z}-\bm{y}|^2}  (\rho_{1}(t,\bm{y})- \rho_{2}(t,\bm{y}))  d\bm{y}\right|\\
			\leq& C\left\|\rho_{1}- \rho_{2}\right\|_{L^{\infty}(\R^3)}\leq C(T)E(t).
		\end{align*}
		and 
		\begin{align*}
			I_2:=&\frac{1}{4\pi}\int_{{\R^3} } \frac{1-\chi(\bm z-\bm y)}{|\bm{z}-\bm{y}|^2}  \left|\rho_{1}(t,\bm{y})- \rho_{2}(t,\bm{y})\right|  d\bm{y}\\
			=&\frac{1}{4\pi}\int_{\R^3}\int_{\R^3}\frac{(1-\chi(\bm z-\bm y))f_1(t,\bm y, \bm w)}{|\bm{z}-\bm{y}|^2}d\bm w d\bm y\\
			&\quad
			-\frac{1}{4\pi}\int_{\R^3}\int_{\R^3}\frac{(1-\chi(\bm z-\tilde{\bm y}))f_2(t,\tilde{\bm{y}}, \tilde{\bm{w}})}{|\bm{z}-\tilde{\bm{y}}|^2}d\tilde{\bm{w}} d\tilde{\bm{y}}
		\end{align*}
		Now we assume, at time $t$,
		\begin{align*}
			&\bm{y}=X^{+}_{1}(t; 0,\bm{x},\bm{v})\quad \bm{w}=V^{+}_{1}(t; 0,\bm{x},\bm{v}),\\
			&\tilde{\bm{y}}=X^{+}_{2}(t; 0,\bm{x},\bm{v})\quad \tilde{\bm{w}}=V^{+}_{2}(t; 0,\bm{x},\bm{v}).
		\end{align*}
		Using the characteristic flow and the constancy of $f_i$ along the characteristics, we can obtain
		\begin{align*}
			I_2=&\frac1{4\pi}\int_{\R^3}\left(\int_{\R^3}\frac{(1-\chi(\bm z-X^+_1(t))f_0(\bm x, \bm v)}{|\bm{z}-X^+_1(t)|^2}d\bm v -\int_{\R^3}\frac{(1-\chi(\bm z-X^+_2(t))f_0(\bm x, \bm v)}{|\bm{z}-X^+_2(t)|^2}d\bm v \right)d\bm x\\ \leq &\frac1{4\pi}\int_{\R^3}\int_{\R^3}\left(\frac{1-\chi(\bm z-X^+_1(t))}{|\bm{z}-X^+_1(t)|^2}-\frac{1-\chi(\bm z-X^+_2(t))}{|\bm{z}-X^+_2(t)|^2}\right)f_0(\bm x, \bm v)d\bm v d\bm x
		\end{align*}
		Hence, by the Lipschitz property of the cutoff function, we have
		\begin{align*}
			|I_2|\leq CD(t)\int_{\R^3}\int_{\R^3}f_0(\bm x, \bm v)d\bm x d\bm v\leq CD(t).
		\end{align*}
		Combining the estimates of $I_1$ and $I_2$ yields
		\begin{align*}
			\left\| \left( \overline{\bm{E_1}}-\overline{\bm{E_2}}\right)\right\|_{L^{\infty}(\R^3)}\leq C\left(E(t)+ D(t) \right) .
		\end{align*}
		The same argument yields
		\begin{align*}
			\left\| \left( \overline{U_1}-\overline{U_2}\right)\right\|_{L^{\infty}(\R^3)}\leq C\left(E(t)+ D(t) \right) .
		\end{align*}
		As before, the difference of nonlinear Poisson equations for $\widehat U_i$ reads
		\begin{align*}
			\Delta (\widehat{U}_{1}-\widehat{U}_{2})=\left( (\widehat{U}_{1}-\widehat{U}_{2})+(\overline{U_1}-\overline{U_2})\right)\int_{0}^{1}\partial_{s}F\left(\bm{x},U_{2}+\theta\left(U_1-U_2 \right)  \right)d\theta.
		\end{align*}
		We can also get that
		\begin{align*}
			&\left\| \left( \widehat{\bm{E_1}}-\widehat{\bm{E_2}}\right) (t)\right\|_{L^{\infty}(\R^3)}=	\left\|\nabla(\widehat{U}_{1}-\widehat{U}_{2}) \right\|_{L^\infty(\R^3)}\\
			\leq& C \left\|\overline U_1-\overline U_2\right\|_{L^\infty(\R^3)}\leq C\left(E(t)+ D(t) \right). 
		\end{align*}
		From \eqref{d-bound} it follows that, for $t\in[0, T]$
		\begin{align*}
			\left\| \left( \bm{E_1}-\bm{E_2}\right) (t)\right\|_{L^{\infty}(\R^3)}\leq C\left(E(t)+ D(t) \right)\leq C(T)E(t),
		\end{align*}
		which implies that
		\begin{align*}
			E'(t)\leq C(T)E(t).
		\end{align*}
		Gronwall's inequality and $E(0)=0$ allow us to conclude that $E(t)\equiv0$, and then $D(t)\equiv0$.
		Thus $f_{1}(t,\bm{x},\bm{v})=f_{2}(t,\bm{x},\bm{v})$ for all $(t, \bm{x}, \bm{v})\in [0,T]\times\R^3\times\R^3$
		. 
	\end{proof}
	
	\begin{proof}[The end of the proof of Theorem~\ref{main1.1}.]
		Using the local existence result in Theorem~\ref{th-3.1}, we apply a continuity argument to establish global existence. Lemma~\ref{lemma4.2} closes the {\it a priori} assumption on the $L^{\frac53}$ norm of $\rho.$ Lemma~\ref{electricity-l1} and Lemma~\ref{derivative-bound} establish the $C^1$ estimates of $f$. Moreover, Lemma~\ref{lem-unique} gives the uniqueness of the resulting solution. This completes the proof of Theorem~\ref{main1.1}.
	\end{proof}

\end{document}